\documentclass[12pt,twoside,reqno]{amsart}
\usepackage{amsmath, amsfonts, amsthm, amssymb,amscd, graphicx, amscd}
\usepackage{float,epsf}
\usepackage[english]{babel}
\usepackage{enumerate}
\usepackage{tikz}

\usepackage{srcltx}
\usepackage{geometry}
\usepackage{verbatim}
\usepackage{mathrsfs}
\usepackage{hyperref}
\usepackage{enumitem} 
\usepackage{esint}

\newcommand{\R}{\mathbb{R}}

\newcommand{\M}{\mathcal{M}}

\newcommand{\eps}{\varepsilon}

 \renewcommand{\O}{{\mathbf O}}

\newtheorem{theorem}{Theorem}[section]
\newtheorem{lemma}[theorem]{Lemma}

\newtheorem{definition}[theorem]{Definition}

\newtheorem{proposition}[theorem]{Proposition}
\newtheorem{corollary}[theorem]{Corollary}
\newtheorem{remark}[theorem]{Remark}

\numberwithin{equation}{section}
\numberwithin{figure}{section}

\newcommand{\norm}[1]{\left\|#1\right\|}

\newcommand{\field}[1]{\mathbb{#1}}

\newcommand{\N}{\field{N}}

\def\intave#1{\int_{#1}\hbox{\llap{$\raise2.3pt\hbox{\vrule
height.9pt width7pt}\phantom{\scriptstyle{#1}}\mkern-2mu$}}}

\newcommand{\sM}{{\mathcal M}}

\renewcommand{\O}{ \Omega}
\newcommand{\sizeofboundary}{R}

\begin{document}
\title[Free boundary structure in long-range segregation]
{Free boundary structure in a fully nonlinear long-range segregation model}

\author{Howen Chuah}
\address{Howen Chuah,
Department of Mathematics, Purdue University,
 150 N. University Street,
 West Lafayette, IN 47907-2067, USA}
\email{hchuah@purdue.edu}

\author{Stefania Patrizi}
\address{Stefania Patrizi,
Department of Mathematics, University of Texas at Austin,  2515 Speedway, Austin, TX 78712, USA}
\email{spatrizi@math.utexas.edu}

\author{Monica Torres}
\address{Monica Torres,
Department of Mathematics, Purdue University,
 150 N. University Street,
 West Lafayette, IN 47907-2067, USA}
 \email{torres@math.purdue.edu}

\keywords{Pucci operators, long-range segregation,
free boundary regularity, fully nonlinear elliptic systems}
\subjclass[2020]{Primary: 35R35, 35J60;
Secondary: 35J47, 35B65, 35D40, 35Q92}

\begin{abstract}
We study the free boundaries arising in the strong competition limit of a fully nonlinear long-range segregation model, in which diffusion is governed by the negative Pucci operator and competing populations interact over a fixed distance $R>0$. Building on our previous work, where convergence to a segregated configuration with supports separated by at least $R$ was established, we first show that this separation is sharp: every free boundary point lies at distance exactly $R$ from the support of a competing population. In dimension two, we study both the regular and singular sets of the free boundary. We prove that, at distance greater
than $R$ from $\partial\Omega$, the singular set is
finite, while the regular set is relatively open
in the free boundary and is locally a $C^1$ curve.
 Under additional local regularity assumptions on the regular free boundary, we also show that two free boundary points realizing the distance $R$ have the same asymptotic opening angle.
 Finally, in arbitrary dimension, we establish local Lipschitz estimates for the limiting functions that are uniform in $R$. As a consequence, as $R\to0^+$, the long-range limiting problem converges, up to subsequences, to the corresponding adjacent segregation free boundary problem.
\end{abstract}

\maketitle

\section{Introduction}

This paper is a first attempt to study both the singular and the regular sets of the free boundaries arising in a fully nonlinear segregation model. More precisely, for $i=1,\ldots,K$, we consider the following fully nonlinear long-range system of elliptic equations:
\begin{equation}
\label{main_problems}
\begin{cases}
\M^-(u_i^\varepsilon)
=
\displaystyle
\frac{1}{\varepsilon}u_i^\varepsilon\,
\sum_{j\neq i}\sup_{B_R(x)}u_j^\varepsilon
& \text{in }\Omega\\[1ex]
u_i^\varepsilon\geq0
& \text{in }\Omega\cup(\partial\Omega)_{\leq R}\\
u_i^\varepsilon=f_i
& \text{on }(\partial\Omega)_{\leq R},
\end{cases}
\end{equation}
where $\Omega$ is a bounded Lipschitz domain in $\R^n$, $\varepsilon>0$, and $0<R\leq1$. The boundary neighborhood is defined by
\[
(\partial\Omega)_{\leq R}
:=
\{x\in\Omega^c:d(x,\partial\Omega)\leq R\},
\]
where
$ d(x,\partial\Omega):=\inf_{y\in\partial\Omega}|x-y|$ 
denotes the distance from $x$ to $\partial\Omega$. The boundary data are nonnegative H{\"o}lder continuous functions whose supports are separated by at least a distance $R$; see assumptions \eqref{fiassumption}--\eqref{uniforminR_bound_f_i}.

The negative extremal Pucci operator $\mathcal M^-$ is defined,
for $u\in C^2$, by
\begin{equation}
\label{Puccidefinition}
\M^-(u)
:=
\inf\left\{
\operatorname{tr}(AD^2u):
A=A^t,\ \lambda I_n\leq A\leq\Lambda I_n
\right\},
\end{equation}
where $0<\lambda\leq\Lambda$ are fixed ellipticity constants.
This operator is uniformly elliptic and fully nonlinear when
$\lambda<\Lambda$. In the special case $\lambda=\Lambda$,
it reduces to a multiple of the Laplacian,
$\M^-(u)=\lambda\Delta u$.

 Each equation in the system is coupled to the others through the nonlocal zero-order interaction term 
 \[
\sup_{B_R(x)}u_j^\varepsilon,
\]
which depends on the parameter $R$.

In a previous paper \cite{ChPaTo26}, the authors proved,
for every fixed $R>0$, the existence of solutions to
system \eqref{main_problems} for every $\eps>0$, as well
as convergence, up to subsequences as $\eps\to0^+$,
to a limiting segregated configuration $(u_1,\ldots,u_K)$
whose supports are separated by a distance of at least $R$.
 In the present paper, we show that this separation
property is sharp and characterize the geometric structure
of the resulting free boundaries $\partial\{u_i>0\}\cap\Omega$
in dimension $n=2$. We also establish, in arbitrary
dimension, local Lipschitz estimates for the limiting
functions that are uniform in $R$.

Formally setting $R=0$ in system \eqref{main_problems} replaces the nonlocal interaction term $\sup_{B_R(x)}u_j^\varepsilon$ by the adjacent interaction $u_j^\varepsilon(x)$, yielding the classical adjacent segregation system. From this perspective, the limiting free boundary problem corresponding to $R>0$ may be viewed as a positive-distance approximation and a regularization of the adjacent free boundary problem arising at $R=0$. Indeed, as $R\to0^+$, the long-range free boundary problem converges to the adjacent one, while for every $R>0$ the free boundaries satisfy a uniform exterior ball condition of radius $R$.

\subsection{Background and motivations}
In population dynamics, the Gause--Lotka\---Volterra models describe the coexistence of species that live in the same territory, diffuse and compete for limited resources.

One of the simplest examples of such models is given by
the following system of equations: for $i=1,\ldots,K$ and $\eps>0$,
\begin{equation}\label{modelproblem}
L_i(u_i^\eps)=\frac{1}{\eps}u_i^\eps F_i(u_1^\eps,\ldots,u_K^\eps)
\end{equation}
in some domain $\Omega$, where $u^\eps_i$ is a positive function representing the density of the $i$-th species, $L_i$ encodes  the diffusion of  $u^\eps_i$, and   $u_i^\eps F_i(u^\eps_1,\ldots,u^\eps_K)/\eps$ models  the  attrition of the  $i$-th species due to competition with the others.  The interaction term $u_iF_i$ is strictly positive whenever $u_i$ and at least one competing population
$u_j$, $j\neq i$, are simultaneously positive.
The smaller the parameter $\eps$, the stronger the competition among species. 
In the limit as $\eps\to0^+$, strong competition forces the species to segregate, meaning $u_iu_j=0$ for $j\neq i$, in such a way that $u_i F_i(u_1,\ldots,u_K)=0. $

A classical example of system \eqref{modelproblem} is given, for $i=1,\ldots,K$ and $\eps>0$, by

\begin{equation}\label{adjacentsegregation}
\Delta u_i^\eps
=
\frac{1}{\eps}u_i^\eps\sum_{j\neq i}u_j^\eps
\qquad\text{in }\Omega.
\end{equation}

The existence of positive solutions to \eqref{adjacentsegregation} for suitable segregated boundary data  was first investigated by Dancer and Du \cite{DancerDu1,DancerDu2} in the case of three species. Convergence to a segregated limit configuration as $\eps\to0^+$ was later established by Dancer, Hilhorst, Mimura, and Peletier \cite{DancerHilMimPel} for two species, and by Conti, Terracini, and Verzini \cite{Conti3} for the general case of $K\geq2$ species. For prescribed boundary data, uniqueness of solutions to both system \eqref{adjacentsegregation} and the corresponding limit system was proved in \cite{WangZhang}; see also \cite{BozorgniaArakelyan}.

The geometry of the resulting  free boundaries $\partial\{u_i>0\}\cap\Omega$ was  investigated  by Caffarelli, Karakhanyan, and   Lin  \cite{CL5} (see also \cite{CL4}). There, it is shown that each free boundary decomposes  into two parts: a regular set,  which is a locally  analytic surface,  and  a singular set,  which is a closed set of Hausdorff dimension at most $n-2$.
   Singular points occur where the boundaries of three or more connected components of the supports meet.  In two dimensions, such points correspond to junctions where the supports meet at equal angles.

For a class of variational competitive systems with the same limiting free boundary problem, we refer to \cite{Conti4,NorisTerrVerz,Soave_Tava_Terr_Zil_16} and the references therein. For related optimal partition problems involving the first eigenvalue of the Laplace operator, see \cite{CL7,Conti6,Conti5}. See also \cite{TavarezTerracini} for a broader class of limiting free boundary systems. We further refer to \cite{NV} for more refined stratification results on the singular set of stationary harmonic maps, and to \cite{Alper,EE} for extensions of the techniques introduced in \cite{NV} to free boundary problems.

The system \eqref{adjacentsegregation}, with the Laplace operator replaced by the fully nonlinear negative Pucci operator defined in \eqref{Puccidefinition}, was studied by Quitalo \cite{V}. Fully nonlinear diffusion operators arise, for instance, in stochastic optimal control, where the underlying dynamics are optimized pointwise in order to maximize or minimize a payoff; see, for example, \cite{Krylov}. From a mathematical point of view, such operators are also of interest because standard variational and energy-based methods are generally not available. Given a bounded Lipschitz domain $\Omega$ and nonnegative,
nontrivial H\"older continuous functions $f_i$ on $\partial\Omega$ satisfying
$f_if_j=0$ for $i\neq j$, \cite{V} establishes the existence of positive solutions 
to the $\varepsilon$-problem and their convergence,
as $\varepsilon\to0^+$, to a limiting segregated configuration  $(u_1,\ldots,u_K)$, with
$ u_i\in C(\overline\Omega)\cap C^{0,1}_{\mathrm{loc}}(\Omega)$, satisfying, for $i=1,\ldots,K$,
\begin{equation}
\label{limitconf_adjacent}
\begin{cases}
u_i\geq0 & \text{in }\Omega\\
u_iu_j=0,\quad i\neq j & \text{in }\Omega\\
\M^-(u_i)=0 & \text{in }\{u_i>0\}\\
\M^-\left(u_i-\displaystyle\sum_{j\neq i}u_j\right)\leq 0 & \text{in }\Omega\\
u_i=f_i & \text{on }\partial\Omega.
\end{cases}
\end{equation}
The fourth condition in \eqref{limitconf_adjacent} may be interpreted as a free boundary condition, since it holds throughout $\Omega$, and hence also across the free boundaries. It couples $u_i$ to the other densities $u_j$, $j\neq i$.

In the case of two populations, Caffarelli, Patrizi,  Quitalo, and Torres \cite{CL3} showed that \eqref{limitconf_adjacent} reduces to a two-phase free boundary problem and that the set of regular points is an open subset of the free boundary, which is locally of class $C^{1,\alpha}$. Analogous results for the parabolic version of this problem have recently been established in \cite{CaseyMihaliaCarroLatorre}. For two-phase free boundary problems governed by fully nonlinear operators, we refer the reader to \cite{AF,DeSilvaSavin,DeSilvaFerrariSalsa,Feldman2001,Wang2000} and the references therein.

 For the free boundary problem \eqref{limitconf_adjacent}, the characterization of the singular set remains an open problem. A main obstruction is that Almgren's monotonicity formula is no longer available for  fully nonlinear diffusions.

This paper is a first attempt to study the singular set in a fully nonlinear setting. We investigate the geometry of the free boundaries arising in the limit as $\eps\to0^+$ of the fully nonlinear long-range segregation system \eqref{main_problems}.

This long-range model was previously introduced by Caffarelli, Patrizi, and Quitalo \cite{CL2} for the Laplace operator in order to model segregation processes in which the growth of species $i$ is inhibited by populations $j$ occupying an entire neighborhood of a point $x$; see, for example, the biological observations in \cite{CuMaMa,MiEiFang}. Unlike in the case of adjacent segregation, here the species segregate at a positive distance from one another.

For the linear version of system \eqref{main_problems},
 uniqueness of solutions for prescribed boundary data
was established by Bozorgnia \cite{Bozorgnia}.

Related variational linear models with segregation at a positive distance were later investigated in \cite{NS1}. Lipschitz estimates uniform in $R$ were established in \cite{NS2} for an optimal partition problem with long-range interactions involving the first eigenvalue of the Laplacian.

In \cite{ChPaTo26}, we proved that, for every fixed $R>0$, solutions of the fully nonlinear long-range system \eqref{main_problems} converge, up to subsequences as $\eps\to0^+$, to a limiting segregated configuration $(u_1,\ldots,u_K)$ whose supports are pairwise separated by a distance of at least $R$. In the present paper, we show that this separation is sharp at the free boundary: each free boundary point lies at distance exactly $R$ from the support of at least one competing population. This sharper geometric description provides the starting point for our analysis of the free boundaries.

On the one hand, segregation at a distance is more delicate
than adjacent segregation, since tools such as the
Alt--Caffarelli--Friedman monotonicity formula for
subharmonic functions cannot be applied directly.
 On the other hand, in these long-range models the free boundaries are semiconvex. This geometric property allows us to introduce a notion of asymptotic convex cone and asymptotic opening angle; see Section~\ref{freeboundaryreg_section}.

We characterize the geometric structure of the free boundaries in dimension $n=2$.  We follow the same strategy as in the linear case \cite{CL2}; however, our proofs are nonvariational, as we explain in Subsection~\ref{strategiessubsection}.

Moreover, in any dimension, we prove local Lipschitz estimates that are uniform in $R$. To the best of our knowledge, such estimates are new even for the linear version of the long-range segregation system \eqref{main_problems}. As a consequence, under suitable assumptions on the boundary data, we show that, as $R\to0^+$,
the solutions of the limiting long-range free
boundary problem obtained from \eqref{main_problems}
as $\eps\to0^+$ converge, up to subsequences, to
a solution of the adjacent free boundary problem
\eqref{limitconf_adjacent}. In this sense, the long-range free boundary problem can be viewed as a geometric regularization of \eqref{limitconf_adjacent}. We hope that this approximation may provide further insight into the adjacent problem.

\begin{figure}[ht]
\centering
\includegraphics[width=0.6\textwidth]{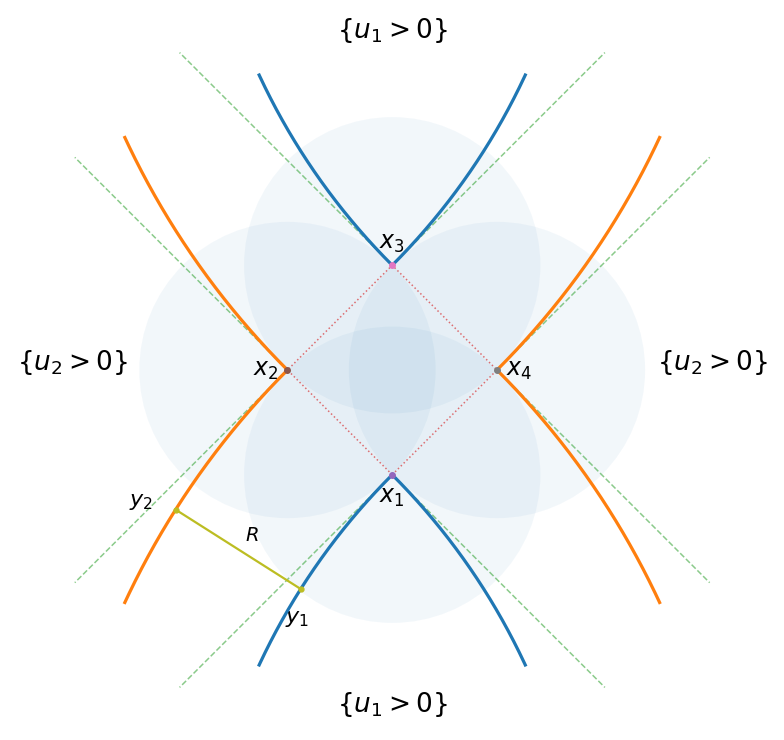}
\caption{A long-range segregation configuration with
four singular free boundary points $x_1,x_2,x_3,x_4$,
all having asymptotic opening angle $\pi/2$.
The dashed lines represent the boundaries of the
asymptotic cones at the four singular points, while the solid curves represent
corresponding free boundary branches separated by
distance $R$.
All other free boundary points are regular, and their
distance to the support of the competing population
is realized at a unique point, as illustrated by
$y_1$ and $y_2$, with $|y_1-y_2|=R$.}
\label{fig:singularpoints}
\end{figure}

\subsection{Assumptions}
Throughout the paper $\Omega\subset\mathbb R^n$   is a bounded Lipschitz
domain and $0<R\le 1$. 
The boundary data
\begin{equation}\label{fiassumption}
f_i:(\partial\Omega)_{\le R}\to\mathbb R,
\qquad i=1,\ldots,K,
\end{equation}
are assumed to be nonnegative and H\"older continuous,
with each $f_i$ nontrivial on $\partial\Omega$.

For every $i=1,\ldots,K$ and every $0<\tau\leq\sup_{(\partial\Omega)_{\le R}}f_i$, there exists $\eta_\tau>0$ such that
       \begin{equation}\label{f_i-f_j_disjointsupport}      
d\left(
\left\{x\in(\partial\Omega)_{\le R}: f_i(x)\ge \tau\right\},
\operatorname{supp} f_j
\right)
\ge R+\eta_\tau       \quad\text{for all }  j \neq i. 
       \end{equation}
       In particular, the supports of the functions $f_i$ are mutually
separated by a distance at least $R$.

 Moreover,       
\begin{equation}
\label{disjointsupportsf_i:ass}
\{f_i>0\}\cap\partial\Omega
\text{ has finitely many connected components,}
\quad i=1,\ldots,K.\end{equation}

 Finally, we assume that the functions $f_i$ are uniformly bounded with
respect to $R$: there exists a constant $C>0$, independent of $R$, such
that
\begin{equation}\label{uniforminR_bound_f_i}
\sup_{(\partial\Omega)_{\le R}}f_i\le C,
\qquad i=1,\ldots,K.
\end{equation}

\subsection{Previous results}
We first recall the results established in  \cite{ChPaTo26}.
\begin{theorem} 
\cite[Theorem 1]{ChPaTo26}
For every $\eps>0$,  there exist positive functions 
$u^{\eps}_1,\ldots, u^{\eps}_K\in  C^{0,\alpha}(\overline{\Omega})\cap C_{loc}^{2,\alpha}(\Omega)$, for some $0 < \alpha < 1$, 
which are solutions of  problem \eqref{main_problems}.
\end{theorem}
\begin{theorem}
\cite[Theorem 2, Corollary 4.6]{ChPaTo26}
\label{main theorem3-old}
For $\eps > 0$,  let $(u^{\eps}_1, \ldots, u^{\eps}_K)$ be  a solution to \eqref{main_problems}. Then there exists a subsequence of $\{(u^{\eps}_1,\ldots, u^{\eps}_K) \}_{\eps > 0}$
that converges locally uniformly in $\Omega$ to a limit configuration $(u_1, \ldots, u_K)$ as $\eps \rightarrow 0^+$. 

Extend each $u_i$ 
by setting
\[
u_i=f_i
\qquad\text{on }(\partial\Omega)_{\le R}, \qquad i=1,\ldots,K.
\]
Then  $(u_1, \ldots, u_K)$
has the following properties:
\begin{enumerate}
 \item  Each function $u_i$ is locally Lipschitz continuous in $\Omega$. More precisely, there exists $C>0$ independent of $R$ such that for every open set
$\widetilde\Omega\Subset\Omega$,  with $d(\widetilde\Omega,\partial\Omega)\geq rR$, $0<r<1$,
\[
\|u_i\|_{C^{0,1}(\widetilde\Omega)}
\le \frac{C}{rR},
\qquad i=1,\ldots,K.
\]
\item  $\mathcal{M}^-(u_i) = 0$ in $\{u_i > 0\}\cap\Omega$,  for $i=1,\ldots, K$.
  \item For any $1\leq i<j\leq K$, the supports of $u_i$ and $u_j$
in $\Omega\cup (\partial\Omega)_{\le R}$ are at distance at least $\sizeofboundary$ from each other. More precisely,  for every $i\neq j$,
\[
u_i=0
\qquad\text{on }
\{x\in \Omega\cup (\partial\Omega)_{\le R}:d(x,\operatorname{supp}u_j)\leq \sizeofboundary\}.
\]
\end{enumerate}
\end{theorem}

\begin{theorem}
\cite[Theorem 3]{ChPaTo26}
\label{main theorem5-old}
Let $x_0 \in \partial\{u_i>0\}\cap\Omega$. Then there exists an exterior tangent ball of radius $R$ to $\{ u_i > 0\}$ at $x_0$.
\end{theorem}

\begin{theorem}
\cite[Theorem 4]{ChPaTo26}
For each $i = 1, \ldots, K$, the set $\{ u_i > 0\}\cap\Omega$ has finite perimeter.  
\end{theorem}
 The following observation will also be useful in the sequel.
\begin{remark}\label{remark-uepsuboutsideO}
Since $u_i^\eps$ is positive in $\Omega$ and vanishes
on $(\partial\Omega)_{\le R}$ wherever $f_i=0$,
it is a viscosity subsolution of the $i$-th
equation in~\eqref{main_problems} in the set
\begin{equation}\label{Aset}
A^i:=
\{x\in\mathbb R^n:d(x,\Omega)<R\}
\setminus\operatorname{supp}f_i.
\end{equation}
\end{remark}
We are now ready to state the main results of the paper.
\subsection{Main results}
Throughout the paper, we denote by $(u_1, \ldots, u_K)$ the limit of a convergent subsequence of $\{(u_1^{\varepsilon}, \ldots, u_K^{\varepsilon})\}_{\varepsilon > 0}$  provided by Theorem~\ref{main theorem3-old}.  
Our first main result shows that the separation property in Theorem \ref{main theorem3-old} is sharp: every {free boundary point} of one population lies at distance exactly $R$  from the support of
another population.
\begin{theorem}
\label{sharpinterface:thm}
Let $x_0\in\partial\{u_i>0\}\cap\Omega$. Then there exists $j\neq i$ such that 
\begin{equation}\label{sharpinterface:thm:formula}\overline{B}_R(x_0)\cap \partial\{u_j>0\}\ne\emptyset .\end{equation}
\end{theorem}

The limiting functions are locally Lipschitz continuous in $\Omega$.
The following proposition shows that they are  continuous up to the boundary.

\begin{proposition}\label{continuityuptotheboundary:prop}
For every $i=1,\ldots,K$, the limiting function $u_i$ belongs to
$C(\overline{\Omega})$.
\end{proposition}

We next study the geometry of the free boundary 
\[
\left(\bigcup_{i=1}^K \partial\{u_i>0\}\right)\cap\Omega.
\]

As described in Definition~\ref{refilsingdef}, free boundary points are classified as either regular or singular. At a regular point, the
distance $R$ from the competing populations is realized at a unique
point, whereas at a singular point it is realized at two or more
distinct points; see Figure~\ref{fig:singularpoints}.

 Our next main result describes the structure of the singular and regular sets of the free boundary in dimension two,  at distance greater than $R$ from
$\partial\Omega$. Set
$$\Omega_R:=\{x\in\Omega\,:\,d(x,\partial\Omega)>R\}.$$

\begin{theorem}
\label{singularsetthm}
Assume $n=2$. The singular set of the free boundary
in $\Omega_R$ is finite. Moreover, the regular set
in $\Omega_R$ is relatively open in the free
boundary and is locally a $C^1$ curve.

\end{theorem}

The next main result establishes the equality of the
asymptotic opening angles at two free boundary points
in $\Omega$ at distance $R$, lying on corresponding
side-by-side free boundary branches
(as illustrated by $x_1$ and $x_2$ in
Figure~\ref{fig:singularpoints}), under additional
local regularity assumptions.
See Definition~\ref{asymptconedef} for the definition
of the opening angle at a free boundary point.

\begin{theorem}\label{equalanglethm}
Assume $n=2$. Let
$x_0\in\partial\{u_i>0\}\cap\Omega$ and
$y_0\in\partial\{u_j>0\}\cap\Omega$,
with $i\neq j$ and $|x_0-y_0|=R$.
Assume that, in neighborhoods of $x_0$ and $y_0$,
the respective free boundaries consist of two
branches meeting only at $x_0$ and $y_0$,
respectively, and that all their points other
than $x_0$ and $y_0$ are regular.
Assume, moreover, that $x_0$ and $y_0$ are the
endpoints of two corresponding side-by-side
free boundary branches, which are locally
of class $C^{1,1}$, with uniform $C^{1,1}$
bounds up to their respective endpoints.
If $\theta_i$ and $\theta_j$ denote the asymptotic
opening angles of $\{u_i>0\}$ at $x_0$ and
$\{u_j>0\}$ at $y_0$, respectively, then
\[
\theta_i=\theta_j.
\]
\end{theorem}

\begin{remark}
By Theorem~\ref{singularsetthm}, if $x_0$ and $y_0$ in Theorem~\ref{equalanglethm} belong to $\Omega_R$,  then there exist
neighborhoods $U$ of $x_0$ and $V$ of $y_0$ such that
\[
(\partial\{u_i>0\}\cap U)\setminus\{x_0\},
\qquad
(\partial\{u_j>0\}\cap V)\setminus\{y_0\}
\]
consist entirely of regular free boundary points. Thus, the regularity of the branches away from
their endpoints is automatic.
Moreover, by Theorem~\ref{main theorem5-old},
these free boundaries satisfy a uniform exterior
ball condition of radius $R$. If, for some $\delta>0$, the corresponding regular
branches in $U$ and $V$ admit exterior tangent balls
of radius $R+\delta$, then both branches are locally
of class $C^{1,1}$, with uniform $C^{1,1}$ bounds
up to their respective endpoints.
See Lemma~\ref{largerballlemma} in
Appendix~\ref{appendix:C11regularity}.
\end{remark}

\begin{remark}
The restriction to $\Omega_R$ in
Theorem~\ref{singularsetthm} ensures that the
points of competing populations realizing the
distance $R$ from a singular point lie in $\Omega$.
In particular, this allows us to use the system
\eqref{main_problems} to exclude the possibility
that a portion of a circle of radius $R$, centered
at a singular point of a competing population,
is contained in the free boundary; see the proof
of Lemma~\ref{isolatedsingularlemma}.
\end{remark}

The preceding results are stated for a fixed $0<R\le1$. For our final
main result, we make the dependence of the limiting functions on $R$
explicit and write $u_i^R$ in place of $u_i$, $i=1,\ldots,K$. We prove, in any dimension, 
that these limiting functions are locally Lipschitz continuous in
$\Omega$, with Lipschitz bounds uniform in $R$.

\begin{theorem}
\label{Uniform_Lip_Thm}
There exists a constant $C>0$, independent of $R$, such that for every open set $\widetilde\Omega\Subset\Omega$, 
\[
\|u_i^R\|_{C^{0,1}(\widetilde\Omega)}\le \frac{C}{d(\widetilde\Omega,\partial\Omega)}
\qquad i=1,\ldots,K.
\]
\end{theorem}
For the following consequence, we also make the dependence of the boundary data on $R$ explicit and write $f_i^R$ in place of $f_i$.

\begin{corollary}
\label{convertoadjacent:cor}
Assume that $f_i^R\to f_i$ uniformly on $\partial\Omega$ as $R\to0^+$. Assume additionally that, for every $\tau>0$, the constant
$\eta_\tau$ in \eqref{f_i-f_j_disjointsupport}
can be chosen independently of $R$. Then, as $R\to0^+$, there exists a subsequence of $\{(u_1^R,\ldots,u_K^R)\}_{R>0}$ converging locally uniformly in $\Omega$ to a limit configuration $(u_1,\ldots,u_K)$. Moreover, each
$ 
u_i\in C(\overline\Omega)\cap C^{0,1}_{\mathrm{loc}}(\Omega),
$ 
and $(u_1,\ldots,u_K)$ solves system \eqref{limitconf_adjacent}.
\end{corollary}

\subsection{Strategies}\label{strategiessubsection}
 In this subsection, we explain the main ideas behind the proofs of some of our results. In contrast to \cite{CL2}, where system~\eqref{main_problems} is studied with the Laplace operator, our arguments are nonvariational. We describe below the main strategies used in the present paper and emphasize the differences with the linear case.

To study the free boundaries of the limiting functions $(u_1,\ldots,u_K)$ arising from system~\eqref{main_problems}, a fundamental step is to identify a free boundary condition coupling $u_i$ with the other functions $u_j$, $j\neq i$.

Fix $i\in\{1,\ldots,K\}$. Let $x_0\in\partial\{u_i>0\}\cap\Omega$,
and assume that there exists an interior tangent ball
$B_\sigma(z_0)\subset\{u_i>0\}\cap\Omega$ 
tangent to $\partial\{u_i>0\}$ at $x_0$.  In the linear case considered in \cite{CL2}, the authors introduce the radial functions
\[
\underline u_i(r)
:=
\inf_{\partial B_r(z_0)}u_i,
\qquad
\overline u_j(r)
:=
\sup_{\partial B_{R+r}(z_0)}u_j,
\qquad j\neq i,
\]
and prove that, for $r$ in a neighborhood $(\sigma-\tau,\sigma+\tau)$ of $\sigma$,
\[
\Delta_r\underline u_i(r)
\leq
\sum_{j\neq i}\Delta_r\overline u_j(r),
\]
where $\Delta_r$ denotes the radial Laplacian. Since $\Delta_r\underline u_i$ is a nonnegative, nonzero measure in $(\sigma-\tau,\sigma+\tau)$, with positive mass at $r=\sigma$, the measure
$ \sum_{j\neq i}\Delta_r\overline u_j$ must also have positive mass at $r=\sigma$. This implies that the support of at least one competing limiting population realizes the distance $R$ from $x_0$.

The same radial argument is used in \cite{CL2} to compare the masses of the radial Laplacians at two free boundary points that realize the distance $R$. This comparison shows that the corresponding limiting functions have the same order of growth near those points. Since, in dimension two, the growth rate of the harmonic functions $u_i$  is determined by the opening angle of the associated asymptotic cone, the two opening angles must coincide.

This strategy is no longer available for fully nonlinear operators, since there is no linear measure associated with $\M^-$ whose mass at the free boundary can be compared as in the Laplace case. We therefore replace the radial measure argument by a viscosity comparison argument.

Assuming that $d(x_0,\operatorname{supp}f_j)>R$ for
every $j\neq i$, we choose $\sigma$ sufficiently small
and, for $x\in B_\sigma(z_0)$ and $0<r<\sigma$,
introduce the inf- and sup-convolutions
\[
\underline u_i(x):=\inf_{B_r(x)}u_i,
\qquad
\overline u_j(x):=\sup_{B_{R+r}(x)}u_j,
\qquad j\neq i.
\]
The effect of these convolutions is to transform free boundaries separated by the distance $R$ into adjacent free boundaries. Moreover, the convolved functions satisfy the viscosity inequality
\[
\M^-\left(
\underline u_i-\sum_{j\neq i}\overline u_j
\right)\leq0
\qquad\text{in }B_\sigma(z_0).
\]
This inequality plays the role of a free boundary condition for the limiting functions. Unlike the fourth condition in the adjacent problem~\eqref{limitconf_adjacent}, it is not symmetric with respect to the interacting populations: in the adjacent case, the roles of $u_i$ and $u_j$ can be interchanged in the free boundary condition, whereas here one population enters through an inf-convolution and the competing populations through sup-convolutions. Nevertheless, the inequality has a similar structural form and provides the coupling needed across the common free boundary of the convolutions.

In the linear case, the mass of the radial Laplacian at the free boundary provides information on the growth of the corresponding solutions. In the fully nonlinear setting, we replace this information by a barrier argument combined with the strong comparison principle. More precisely, suitable radial barriers for the Pucci operator are compared with
$ 
\underline u_i-\sum_{j\neq i}\overline u_j.
$ 
If the competing populations did not have the required growth near the common free boundary, the barrier and the convolved function would touch at an interior point, contradicting the strong comparison principle. In this way, the strong comparison principle replaces the comparison of the masses of the Laplacian used in \cite{CL2}. This mechanism is used both to establish the sharp separation property and to compare the growth of solutions at free boundary points realizing the distance $R$.

We finally comment on the choice of the negative Pucci operator. The geometric results of this paper remain valid if $\M^-$ is replaced by the positive Pucci operator $\M^+$. More generally, the arguments rely on uniform ellipticity,  positive homogeneity, invariance of the operator under translations and rotations, and on the existence and qualitative properties of positive homogeneous solutions in cones. The latter allow us to relate the growth of the solutions near a free boundary point to the opening angle of the corresponding asymptotic cone.

The situation is different for the uniform-in-$R$ Lipschitz estimate of Theorem~\ref{Uniform_Lip_Thm}, which is new even in the case of the Laplace operator.
Here, the choice of $\M^-$ plays an essential role. Indeed, the limiting functions $u_i$ satisfy
$\M^-(u_i)\geq0$ in $\Omega$ and are therefore subharmonic; see Appendix~\ref{appendix:pucci}.
The corresponding sup-convolutions are also subharmonic in the regions where they are defined. This allows us to apply the Alt--Caffarelli--Friedman monotonicity formula to control the growth of the populations near the free boundary. This growth control is a key ingredient in obtaining estimates that are uniform as $R\to0^+$. For this reason, our proof of Theorem~\ref{Uniform_Lip_Thm} does not directly extend to $\M^+$.

\subsection{Organization of the paper}
The paper is organized as follows. In Section~\ref{sharpcharsec}, we prove the exact separation property of the free boundaries stated in Theorem~\ref{sharpinterface:thm}. In Section~\ref{freeboundaryreg_section}, we study the local geometry of the free boundary in dimension two and establish boundary growth estimates near regular and singular points. In Section~\ref{singularsetthm:sec}, we first prove the continuity
of the limiting functions up to the boundary, then prove
Theorem~\ref{singularsetthm}. In Section~\ref{equalanglethm:sec}, we prove Theorem~\ref{equalanglethm}. In Section~\ref{Uniformestsec}, we prove the uniform Lipschitz estimate of Theorem~\ref{Uniform_Lip_Thm} and deduce Corollary~\ref{convertoadjacent:cor}.

The appendices collect several auxiliary results used throughout the paper. In Appendix~\ref{appendix:pucci}, we recall basic properties of the Pucci extremal operators, including the Harnack inequality, interior $C^{2,\alpha}$ regularity, and the comparison and strong comparison principles. In Appendix~\ref{appendix:barriers}, we construct barrier functions for the negative Pucci operator and derive the boundary estimates used in the proofs. In Appendix~\ref{appendix:subharmonic}, we recall a decay estimate for nonnegative subharmonic functions whose positivity set has small measure. In Appendix~\ref{appendix:monotonicity}, we recall the Alt--Caffarelli--Friedman monotonicity formula.
Finally, in Appendix~\ref{appendix:C11regularity},
we provide a geometric sufficient condition for the
$C^{1,1}$ regularity of corresponding free boundary
branches.

\subsection{Notations}
Throughout the paper, we denote by $C>0$ a constant
that may depend on the dimension $n$, the ellipticity constants $\lambda,\Lambda$, the number of populations $K$, the domain $\Omega$, and the boundary data $f_i$, unless
otherwise specified. For estimates uniform in $R$, the dependence on the boundary data is only through the uniform $L^\infty$ bound in \eqref{uniforminR_bound_f_i}.

We let $B_r(x_0)$ and $\overline{B}_r(x_0)$ denote the open and closed balls, respectively, of radius $r>0$ centered at $x_0\in\R^n$.

Given a subset $E\subset\R^n$, we denote by $\partial E$ and $|E|$ its topological boundary and Lebesgue measure, respectively.

The support of a function $f$ is denoted by $\operatorname{supp}f$.

For $0<\alpha\leq 1$ and $k\in\N\cup\{0\}$, we denote by $C^{k,\alpha}(E)$ the usual class of functions with bounded $C^{k,\alpha}$ norm on $E\subset\R^n$. For $\alpha=0$, we simply write $C^k(E)$.

For $i=1,\ldots,K$, we denote the positivity set of $u_i$ in $\Omega$ by
\begin{equation}\label{S_idef}
S_i:=\{x\in\Omega:u_i(x)>0\}.
\end{equation}

\section{A sharp characterization of the interfaces}\label{sharpcharsec}

In this section, we prove that every free boundary point of one population lies at distance exactly $R$ from the support of another population. The proof is based on a viscosity argument involving sup- and inf-convolutions.

\begin{lemma}\label{suponballs-lemma}
Let $\rho > 0$, and define
\[
\overline{u}_i^\varepsilon(x) := \sup_{B_\rho(x)} u_i^\varepsilon,
\qquad 
\underline{u}_i^\varepsilon(x) := \inf_{B_\rho(x)} u_i^\varepsilon,
\]
\[
A^i_\rho:=\{\, x \in A^i : d(x, \partial A^i) > \rho \,\}, \qquad \O_\rho:=\{\, x \in \Omega : d(x, \partial \Omega) > \rho \,\},
\]
where $A^i$ is defined as in \eqref{Aset}. 
Then $\overline{u}_i^\varepsilon$ and $\underline{u}_i^\varepsilon$ satisfy, respectively,  the following inequalities in the viscosity sense:
\[
\M^- \overline{u}_i^\varepsilon(x)
  \ge \frac{1}{\varepsilon}\,\overline{u}_i^\varepsilon(x)
     \sum_{j \ne i}  \sup_{{B}_R(\overline{z}^x_i)}  u_j^\varepsilon\qquad\text{in }
    A^i_\rho,
\]
\[
\M^- \underline{u}_i^\varepsilon(x)
  \le \frac{1}{\varepsilon}\,\underline{u}_i^\varepsilon(x)
     \sum_{j \ne i} \sup_{{B}_R(\underline{z}^x_i)}  u_j^\varepsilon \qquad\text{in }
    \O_\rho,
\]
where $\overline{z}^x_i, \underline{z}^x_i \in \overline{B}_\rho(x)$ are points at which the corresponding supremum and infimum are attained in $\overline{B}_\rho(x)$.
\end{lemma}

\begin{proof}
We prove the inequality for $\overline{u}_i^\varepsilon$; the inequality for $\underline{u}_i^\varepsilon$ follows by a similar argument. 
We use a classical viscosity argument. 
Let $x_0\in A^i_\rho$. Then, $\overline B_\rho(x_0)\subset A^i$. Let $\phi$ be a smooth test function such that $\overline{u}_i^\varepsilon-\phi$ has a local maximum at $x_0$, 
 that is, for all $y$ in a neighborhood of $x_0$, 
\begin{equation}\label{supbal-lemmine1}\overline{u}_i^\varepsilon(y)-\phi(y)\leq \overline{u}_i^\varepsilon(x_0)-\phi(x_0).\end{equation} 
Let $\overline z\in \overline B_\rho(x_0)$ be such that $\overline{u}_i^\varepsilon(x_0)=u_i^\eps(\overline z)$. For simplicity, we omit  the dependence of 
 $\overline z$ on  $i$ and $x_0$.  Define $\psi(x):=\phi(x+x_0-\overline z)$. Then, 
 from \eqref{supbal-lemmine1}, for all $x$ in a neighborhood of $\overline z$,
 \begin{align*}
\overline{u}_i^\varepsilon(x+x_0-\overline z)-\phi(x+x_0-\overline z)\leq  \overline{u}_i^\varepsilon(x_0)-\phi(x_0)=u_i^\eps(\overline z)-\psi(\overline z).
\end{align*}
On the other hand, since $x\in\overline B_\rho(x+x_0-\overline z)$, by the definition of $\overline{u}_i^\varepsilon$, we have 
$$\overline{u}_i^\varepsilon(x+x_0-\overline z)-\phi(x+x_0-\overline z)=\overline{u}_i^\varepsilon(x+x_0-\overline z)-\psi(x)\geq  u_i^\eps(x)-\psi(x).$$
Combining these  inequalities, we see that $\overline z$ is a local maximum point of  $u_i^\eps-\psi$. Since $\overline z$ belongs to $A^i$ and $u^\eps_i$ is a viscosity subsolution of the $i$-th equation of \eqref{main_problems} in $A^i$ (recall Remark \ref{remark-uepsuboutsideO}), it follows that 
$$\M^- \psi(\overline z)\geq \frac{1}{\eps}\, u^{\eps}_i(\overline z) \sum_{j \ne i} \sup_{{B}_R(\overline{z})}  u_j^\varepsilon.$$
Since $\M^-\psi(\overline z)=\M^-\phi(x_0)$ and $u_i^\eps(\overline z)=\overline{u}_i^\varepsilon(x_0)$, we obtain 
$$\M^- \phi(x_0)\geq \frac{1}{\eps}\, \overline u^{\eps}_i(x_0) \sum_{j \ne i} \sup_{{B}_R(\overline{z})}  u_j^\varepsilon.$$
This proves the viscosity inequality for  $\overline{u}_i^\varepsilon$.

\end{proof}

We are now ready to prove our first main result.

\subsection{Proof of Theorem~\ref{sharpinterface:thm}}
\begin{proof} Let $S_i$ be defined as in \eqref{S_idef}.

It is enough to prove the theorem for a point $x_0$ at  which $S_i$ admits an interior tangent ball, since such points are dense in $\partial S_i$. 

Thus, we may assume that there exist $z_0$ and $\sigma>0$ such that 
\begin{equation}\label{tangentsigmaballThm1}B_\sigma(z_0)\subset S_i\qquad\text{and} \qquad  {\partial B_\sigma(z_0)\cap {\partial S_i}=\{x_0\}}.\end{equation}
By Theorem \ref{main theorem3-old}, we have  $d(x_0,\operatorname{supp}f_j)\ge R$ for all $j\neq i$. If equality holds, i.e., $d(x_0,\operatorname{supp}f_j)=R$ for some $j$,
then the separation property implies \eqref{sharpinterface:thm:formula}.
Hence, we may assume that
\begin{equation*}d(x_0,\operatorname{supp}f_j)>R,\qquad j\neq i.
\end{equation*}
Since $x_0$ is an interior point of $\O$, and in view of  the above inequality, we may choose    $\sigma$  sufficiently small so that
\begin{equation}\label{sharpinterface:thm-ine3}\begin{split}&B_{\sigma}(z_0)\subset \O_{\sigma}:=\{x\in\O\,:\,d(x,\partial\O)>\sigma\},\\&
B_\sigma(z_0)\subset A^j_{R+\sigma}:=\{x\in A^j\,:\,d(x,\partial A^j)>R+\sigma\},\quad j\ne i,
\end{split}\end{equation} 
where the sets $A^j$ are defined in \eqref{Aset}. 

For $r\in(0,\sigma)$ and $x\in \overline B_{\sigma}(z_0)$, define
$$\underline u_i^\eps(x):=\inf_{B_r(x)}u_i^\eps,\qquad\underline u_i(x):=\inf_{B_r(x)}u_i,$$
and 
$$\overline u_j^\eps(x):=\sup_{B_{R+r}(x)}u_j^\eps,\qquad\overline u_j(x):=\sup_{B_{R+r}(x)}u_j,\qquad j\neq i. $$
By \eqref{sharpinterface:thm-ine3} and Lemma \ref{suponballs-lemma}, the functions $\underline u_i^\eps$ and $\overline u_j^\eps$ satisfy, in the viscosity sense, 
\[
\M^- \underline{u}_i^\varepsilon(x)
  \le \frac{1}{\varepsilon}\,\underline{u}_i^\varepsilon(x)
     \sum_{j \ne i} \sup_{B_R(\underline{z}^x_i)}u_j^\varepsilon, \qquad
    x\in B_\sigma(z_0),
\]
and 
\[
\M^- \overline{u}_j^\varepsilon(x)
  \ge \frac{1}{\varepsilon}\, \overline{u}_j^\varepsilon(x)
     \sum_{k\ne j} \sup_{B_{R}(\overline{z}^x_j)}u_k^\varepsilon\ge \frac{1}{\varepsilon}\, \overline{u}_j^\varepsilon(x) \sup_{B_{R}(\overline{z}^x_j)}u_i^\varepsilon,\qquad x\in
    B_\sigma(z_0),
\]
where $\underline{z}^x_i\in \overline B_r(x)$  is a point where the infimum of $u_i^\varepsilon$ in $\overline B_r(x)$ is attained, and 
 $\overline{z}^x_j \in \overline{B}_{R+r}(x)$ is a point where  the supremum of $u_j^\varepsilon$ in $\overline B_{R+r}(x)$ is attained.

 Note that $\overline B_R(\overline{z}^x_j)\cap\overline B_r(x)\ne \emptyset$. Let $\overline y_j^x\in \overline B_R(\overline{z}^x_j)\cap\overline B_r(x)$.  Then 
 $$\underline{u}_i^\varepsilon(x)=\inf_{B_r(x)}u_i^\eps\leq u_i^\eps(\overline y_j^x) \leq  \sup_{B_{R}(\overline{z}^x_j)}u_i^\varepsilon.$$
 Moreover, since $B_R(\underline{z}^x_i)\subset B_{R+r}(x)$, it follows that
 $$\sup_{B_R(\underline{z}^x_i)}u_j^\varepsilon\leq \sup_{B_{R+r}(x)}u_j^\varepsilon=\overline{u}_j^\varepsilon(x).$$
 We therefore conclude that, in $ B_\sigma(z_0)$, 
 \begin{equation*}\begin{split}
 \M^- \left(\underline{u}_i^\varepsilon-\sum_{j\ne i}\overline{u}_j^\varepsilon\right)&\leq \M^- (\underline{u}_i^\varepsilon)-\M^-\left(\sum_{j\ne i}\overline{u}_j^\varepsilon\right)\leq 
 \M^- (\underline{u}_i^\varepsilon)-\sum_{j\ne i}\M^-(\overline{u}_j^\varepsilon)\\&
 \leq \frac{1}{\varepsilon}\sum_{j\neq i}\left[\underline{u}_i^\varepsilon(x)\sup_{B_R(\underline{z}^x_i)}u_j^\varepsilon-\overline{u}_j^\varepsilon(x) \sup_{B_{R}(\overline{z}^x_j)}u_i^\varepsilon   \right]
 \leq0,
 \end{split}\end{equation*}
 in the viscosity sense (see Appendix~\ref{appendix:pucci}). 

 By the comparison principle, we have
$0\leq u_j^\eps\leq\Phi_j$ in $\Omega$,
where $\Phi_j\in C(\overline\Omega)$ solves
$\mathcal M^-(\Phi_j)=0$ in $\Omega$ with
boundary datum $f_j$.
Since, by \eqref{sharpinterface:thm-ine3},
the balls $B_{R+r}(x)$ remain uniformly away from
$\operatorname{supp}f_j$, the function $\Phi_j$
vanishes wherever these balls intersect
$\partial\Omega$.
This observation, together with the above estimate,
the local uniform convergence of $u_j^\eps$ in
$\Omega$, and the fact that $u_j^\eps=u_j=f_j$
on $(\partial\Omega)_{\leq R}$, ensures that
$\overline u_j^\eps\to\overline u_j$ locally
uniformly in $B_\sigma(z_0)$.
The local uniform convergence of
$\underline u_i^\eps$ to $\underline u_i$
follows directly from the local uniform
convergence of $u_i^\eps$ in $\Omega$.

Therefore, passing to the limit as $\eps\to0^+$ and using the stability of viscosity inequalities, we obtain
 \begin{equation}\label{sharpinterface:thm:u_i-u_j}
 \M^- \left(\underline{u}_i-\sum_{j\ne i}\overline{u}_j\right)\le 0\qquad\text{in } B_\sigma(z_0), 
 \end{equation}
 in the viscosity sense.

 Now, if $x\in B_\sigma(z_0)\cap\{x\,:\,d(x,\partial S_i)\leq r\}$, since $\overline B_r(x)$ contains points where $u_i$ vanishes, we have $\underline{u}_i(x)=0$. 
 If instead $x\in B_\sigma(z_0)\cap\{x\,:\,d(x,\partial S_i)>r\}$, since  $\overline B_r(x)\subset S_i$ we have $\underline{u}_i(x)>0$.

On the other hand,  by Theorem~\ref{main theorem3-old}-(3), we have 
  $$B_{R+r}(x)\cap \{u_j>0\}=\emptyset,\qquad j\neq i$$  whenever $ x\in B_\sigma(z_0)\cap\{x\,:\,d(x,\partial S_i)\geq r\}$. This implies  that 
   \begin{equation}\label{sharpinterface:thm:uj0}\overline{u}_j=0\qquad\text{in } B_\sigma(z_0)\cap\{x\,:\,d(x,\partial S_i)\geq r\},\qquad j\neq i.
   \end{equation}
We claim that
\begin{equation}\label{sharpinterface:thm:finalcase2}
\sum_{j\ne i}\overline u_j\not\equiv0
\qquad\text{in }B_\sigma(z_0)\cap
\{x:d(x,\partial S_i)<r\}.
\end{equation}
Suppose, by contradiction, that this is not the case.
Then, by \eqref{sharpinterface:thm:uj0},
we have $\overline u_j\equiv0$ in $B_\sigma(z_0)$
for every $j\neq i$.
Consequently, by \eqref{sharpinterface:thm:u_i-u_j},
\[
\mathcal M^-(\underline u_i)\leq0
\qquad\text{in }B_\sigma(z_0).
\]
On the other hand, setting
\[
e_0:=\frac{z_0-x_0}{|z_0-x_0|},
\]
we have
\[
\underline u_i(x_0+re_0)=0,
\qquad
\underline u_i(z_0)>0.
\]
Since $\underline u_i$ is nonnegative, this
contradicts the strong minimum principle.
Therefore, \eqref{sharpinterface:thm:finalcase2}
holds.

Since \eqref{sharpinterface:thm:finalcase2} holds for every $r\in(0,\sigma)$, 
there exist a sequence $\{r_k\}$ with $r_k\to 0^+$ as $k\to\infty$, 
an index $j\neq i$, and points
$ \overline{x}_j^{r_k}\in B_\sigma(z_0)
\cap \{x:d(x,\partial S_i)<r_k\}$ 
such that $
\overline{u}_j(\overline{x}_j^{r_k})>0.$
 For each $k$, let $ \overline{z}_j^{r_k}\in\overline{B}_{R+r_k}(\overline{x}_j^{r_k})$
be such that
\[
u_j(\overline{z}_j^{r_k})
=
\overline{u}_j(\overline{x}_j^{r_k})
>0.
\]
Since,  by \eqref{tangentsigmaballThm1}, $\overline{B}_\sigma(z_0)\cap \partial S_i=\{x_0\}$,
we have $\overline{x}_j^{r_k}\to x_0$ as $k\to\infty.$ 
Up to passing to a subsequence, we may assume that 
$\overline{z}_j^{r_k}\to \overline{z}$ 
for some $\overline{z}\in \overline{B}_R(x_0)$.
By Theorem~\ref{main theorem3-old}-(3), we have 
$u_j=0$ in $\overline{B}_R(x_0).$
On the other hand,
$ 
u_j(\overline{z}_j^{r_k})>0,$ 
and hence $\overline{z}\in \overline{\{u_j>0\}}$. Therefore 
$\overline{z}\in \partial\{u_j>0\}$, and 
\eqref{sharpinterface:thm:formula} follows.
\end{proof}

\section{Free boundary geometry in dimension two}\label{freeboundaryreg_section}

Throughout this section, we assume $n=2$.
We introduce regular and singular free boundary points
and their associated asymptotic cones. We also recall
homogeneous solutions of the Pucci equation in
two-dimensional cones and establish boundary growth
estimates for the limiting functions near the free
boundary.
 \subsection{Solutions of the Pucci equation in 2-D cones}

 Existence and uniqueness of homogeneous solutions to the Pucci equation in cone-like domains of $\R^n$, $n\geq 2$, have been investigated in 
 \cite{ArmSirSmart, Miller,Oddson}. Explicit expressions for solutions in two-dimensional cones were derived in \cite{Leoni}.
In Theorem~\ref{Puccisolconesthm} below,  we summarize some results from \cite{Leoni,Miller} in the special case of cones in $\R^2$.

 Since the Pucci operator is invariant under rotations and translations, it suffices to
consider cones of the form
$$ \mathcal C_{\theta_0}:=\{\rho(\cos\theta,\sin\theta)\,:\,\rho\geq 0,\,0\leq\theta\leq \theta_0\}, $$
for $0< \theta_0<2\pi$, where $\rho\geq 0$ and $\theta\in [0,2\pi)$  denote the standard polar coordinates in $\R^2$.

\begin{theorem}\label{Puccisolconesthm}
There exists a unique number $\alpha=\alpha(\theta_0, \lambda,\Lambda)>0$, depending on $\theta_0$ and the ellipticity constants $\lambda$ and $\Lambda$,  such that the Dirichlet problem
\begin{equation}\label{Puccisolconeeq}
\begin{cases}
\sM^- v=0&\text{in }\operatorname{int}\!\left(\mathcal C_{\theta_0}\right)\\
v=0&\text{on }\partial \mathcal C_{\theta_0}
\end{cases}
\end{equation}
admits a solution $v\in C(\overline{\mathcal C_{\theta_0}})$ of the form
$$
v(\rho,\theta)=\rho^\alpha\phi(\theta),
$$
which is positive in $\operatorname{int}(\mathcal C_{\theta_0})$. Moreover,
\begin{itemize}
\item[i)]  $v$ is unique up to multiplicative constants;
\item[ii)] $\phi_\theta(0)>0>\phi_\theta(\theta_0)$;
\item[iii)] $\alpha(\cdot, \lambda,\Lambda)>0$ is continuous and strictly decreasing;
\item[iv)] $\alpha(\pi, \lambda,\Lambda)=1$. 
\end{itemize}

\end{theorem}
In the linear case $\lambda=\Lambda$, the positive homogeneous solution $v$, normalized by $\phi\left(\frac{\theta_0}{2}\right)=1$, is given by
$$v(\rho,\theta)=\rho^\alpha \sin\left(\alpha\theta\right),\qquad \alpha=\frac{\pi}{\theta_0}.$$  
\begin{lemma}\label{Puccisolconeboundarylem}
Let $0 < \theta_0 \le \pi$, and let $v_0$ be the
positive homogeneous solution of
\eqref{Puccisolconeeq} normalized by
$\phi\left(\frac{\theta_0}{2}\right)=1$.
Then there exist constants $c_0, C_0 > 0$ { depending on $\theta_0,\lambda,\Lambda$}, such that
\[
c_0 \, \rho^{\alpha - 1} d(x,\partial \mathcal C_{\theta_0})
\;\le\;
v_0(x)
\;\le\;
C_0 \, \rho^{\alpha - 1} d(x,\partial \mathcal C_{\theta_0})
\quad
\text{for all } x \in \mathcal C_{\theta_0}.
\]
\end{lemma}
\begin{proof}
We prove the estimate for points $x=\rho(\cos\theta,\sin\theta)\in \mathcal C_{\theta_0}$ with $\theta\in\left[0,\frac{\theta_0}{2}\right]$. The case $\theta\in\left(\frac{\theta_0}{2},\theta_0\right]$ is analogous.   

For 
$\theta\in\left[0,\frac{\theta_0}{2}\right]$, we have
$$d(\rho(\cos\theta,\sin\theta),\partial   \mathcal  C_{\theta_0})=\rho\sin\theta.$$ 
Since, for $\theta\in[0,\frac{\pi}{2}]$, we have
$$\frac{2}{\pi}\theta\leq \sin\theta\le \theta, $$ we obtain
 $$ \frac{2}{\pi} \rho\theta  \leq d(\rho(\cos\theta,\sin\theta),\partial   \mathcal  C_{\theta_0})\leq  \rho\theta.$$
Now,   since $\phi(0)=0$,  $\phi(\theta)>0$ for $\theta\in(0,\frac{\theta_0}{2}]$, and  $\phi_\theta(0)>0$ by Theorem \ref{Puccisolconesthm}-(ii), there exist $c,C>0$ such that 
 \[
c\theta\le \phi(\theta)\le C\theta,
\qquad 0\leq \theta\le \frac{\theta_0}{2}.
\]
Hence,
\[
c\rho^\alpha\theta
\le v_0(x)=\rho^\alpha\phi(\theta)
\le C\rho^\alpha\theta.
\]
 Combining the above inequalities, the lemma follows.
\end{proof}


\subsection{Singular and regular points, and asymptotic cones}
 For $i=1,\ldots,K$, recall that $S_i$ is defined as in \eqref{S_idef}. We also define
\[
\widetilde S_i:=\{x\in\Omega\cup(\partial\Omega)_{\leq R}:u_i(x)>0\},
\]
and
\begin{equation}\label{C_idef}
C_i:=\bigcup_{j\neq i}\widetilde S_j.
\end{equation}
Since, by Theorem~\ref{main theorem3-old}-(3)
and assumption~\eqref{f_i-f_j_disjointsupport},
the sets $\widetilde S_j$ are mutually separated
by at least distance $R$, we have
$\partial C_i=\cup_{j\neq i}\partial\widetilde S_j$.
Moreover, by this separation property and by
Theorem~\ref{sharpinterface:thm},
for every $x\in\partial S_i\cap\Omega$ there exists
$y\in\partial C_i$ such that $B_R(y)$ is an exterior
tangent ball to $S_i$ at $x$.
We say that $x$ realizes the distance to $C_i$ at $y$.

Following  \cite{CL2}, we define regular and singular points of the free boundary $ \partial S_i\cap\Omega$ as follows.

\begin{definition}
\label{refilsingdef}
A point $x \in \partial S_i \cap \Omega$ is called \emph{singular} if it realizes the distance to $C_i$ at two or more distinct points  of $\partial C_i$. 
A point $x \in \partial S_i \cap \Omega$ is called \emph{regular} if it is not singular.
\end{definition}   
Let  $x\in\partial S_i\cap\Omega$, and let $B_R(y_1)$ and $B_R(y_2)$ be exterior tangent balls to $S_i$ at $x$, with 
$y_1,\,y_2 \in \partial C_i$. 
We denote by $\mathcal C(y_1,y_2)$  the closed convex cone with vertex at $x$ bounded by the two tangent lines to
 $\partial B_R(y_1)$ and  $\partial B_R(y_2)$ at $x$  and whose interior does not intersect either ball. When $y_1=y_2$,  the cone $\mathcal C(y_1,y_2)$ is a half-plane.
We call the \emph{asymptotic cone} at $x$
 the cone with vertex at $x$ obtained as the intersection of all cones generated by pairs of exterior tangent balls at $x$.
More precisely, we give the following definition.  

\begin{definition}\label{asymptconedef}
 Let  $x\in\partial S_i\cap\Omega$. The cone
 $$\bigcap \{\mathcal C(y_1,y_2)\,:\,y_1,y_2\in\partial C_i, |y_1-x|=|y_2-x|=R\}$$
 is called the  asymptotic cone of $S_i$ at $x$. 
 If $\theta\in[0,\pi]$ denotes the opening angle of the asymptotic cone  at $x$, we say that $S_i$ has angle $\theta$ at $x$. \end{definition}
 
Note that the limiting cases $\theta=0$ and $\theta=\pi$ correspond to a cusp and to a regular point, respectively.
When $\theta=0$, the asymptotic cone may be
a half-line or a line.

If all free boundary points in a neighborhood of $x\in\partial S_i\cap\Omega$  are regular, then the free boundary is locally a $C^1$ curve. This fact is stated precisely in the following proposition, whose proof can be found in \cite{CL2}.

 \begin{proposition}
     \cite[Lemma 8.3]{CL2}\label{C1freeboundarylem}
 Assume that there exists an open subset $U$ of $\Omega$ such that any point of $U\cap \partial S_i$ is regular. Then $U\cap\partial S_i$ is a $C^1$ curve. 
 \end{proposition}
 
 
 \subsection{Boundary behavior around corners}  

 We begin with a result about the boundary behavior of subsolutions and supersolutions around the vertex of a convex cone. 
 \begin{lemma}\label{lemmadecayoncones}
 For $0<\theta_0\leq \pi$,  let 
 $$\mathcal C_{\theta_0}:=\{\rho(\cos\theta,\sin\theta)\,:\,\rho\geq 0,\,0\leq \theta\leq \theta_0\}.$$
 Let $r_0>0$, and let $u_1,\,u_2\in C(\overline{\mathcal C_{\theta_0}\cap B_{2r_0}(0)})$ satisfy, in the viscosity sense, 
 \begin{equation*}
 \begin{cases}
 \sM^- u_1\leq 0\leq \sM^- u_2&\text{in }\operatorname{int}\!\left(\mathcal C_{\theta_0}\right)\cap B_{2r_0}(0)\\
 u_1,\,u_2\geq 0&\text{in }\mathcal C_{\theta_0}\cap B_{2r_0}(0)\\
 u_1\geq0=u_2&\text{on }\partial \mathcal C_{\theta_0}\cap B_{2r_0}(0).
 \end{cases}
 \end{equation*} 
  Assume in addition that $u_1\not\equiv0$. Then there exist constants $c,C>0$ depending on $r_0$, $\theta_0$,  $\lambda$, $\Lambda$, $u_1$ and $u_2$ such that 
  $$u_1\geq c\rho^{\alpha-1}d(x, \partial \mathcal C_{\theta_0}),\qquad u_2\leq C\rho^{\alpha-1}d(x,\partial \mathcal C_{\theta_0}),$$
 for all $x\in \mathcal C_{\theta_0}\cap B_{r_0}(0)$, where $\alpha=\alpha(\theta_0,\lambda,\Lambda)$ is defined as in
Theorem~\ref{Puccisolconesthm}.  
\end{lemma}
\begin{proof}
Let us prove the inequality for $u_1$. The inequality for $u_2$ follows by a similar argument. 
There exists $0<s_0<r_0/2$, depending only on $\theta_0$ and $r_0$,  
such that at every point of
\begin{equation}\label{piececone:lemmadecayoncones}\partial \mathcal C_{\theta_0}\cap\left\{\frac{r_0}{2}<|x|<\frac{3r_0}{2}\right\}
\end{equation}
there is an interior tangent ball of radius $2s_0$. Let
\[
m := \min \left\{
u_1(x)
:\;
x \in \mathcal C_{\theta_0}\cap \overline  B_{\frac{3r_0}{2}}(0),
\;
d\bigl(x,\partial \mathcal C_{\theta_0}\bigr)\ge s_0
\right\}.
\]  Since $u_1\not\equiv 0$, the strong minimum principle implies $m>0$. 

  For $x \in \mathcal C_{\theta_0}\cap \partial B_{r_0}(0)$ such that 
$d\bigl(x,\partial \mathcal C_{\theta_0}\bigr)\ge s_0$, since $d\bigl(x,\partial \mathcal C_{\theta_0}\bigr)\le |x|= r_0$, we have
  $$u_1(x) \ge m\geq \frac{m}{r_0}d\bigl(x,\partial \mathcal C_{\theta_0}\bigr).$$ 
   On the other hand, by Lemma~\ref{susolution-tangentballlem}, applied to the interior tangent balls to the set  in \eqref{piececone:lemmadecayoncones}, there exists $k_1>0$ depending on $s_0$, $\lambda$, $\Lambda$  such that
\[
u_1(x) \ge k_1m \, d\bigl(x,\partial \mathcal C_{\theta_0}\bigr),
\]
for all $x \in \mathcal C_{\theta_0}\cap \partial B_{r_0}(0)$ with 
$d\bigl(x,\partial \mathcal C_{\theta_0}\bigr)\le s_0$.
Combining these two estimates, we conclude that there exists $k_2>0$, depending on $r_0$, $\theta_0$, $\lambda$, $\Lambda$ and $m$, such that
\[
u_1(x) \ge k_2 \, d\bigl(x,\partial \mathcal C_{\theta_0}\bigr)
\qquad
\text{for all } x \in \mathcal C_{\theta_0}\cap \partial B_{r_0}(0).
\]
  Let $v_0$ be the solution of \eqref{Puccisolconeeq} given by Theorem~\ref{Puccisolconesthm} such that $\phi\left(\frac{\theta_0}{2}\right)=1$.
  By Lemma \ref{Puccisolconeboundarylem}, there exists 
$C_0>0$ such that 
$$v_0(x)\le C_0 r_0^{\alpha-1}d(x,\partial \mathcal C_{\theta_0})\quad \text{for all }x\in   \mathcal  C_{\theta_0}\cap\partial B_{r_0}(0).$$
Combining the above inequalities yields
$$u_1\geq c v_0\qquad\text{on }  \mathcal  C_{\theta_0}\cap\partial B_{r_0}(0),$$
for some $c>0$ depending on $r_0$, $\theta_0$, $\lambda$, $\Lambda$ and $m$.  Since we also have 
$$u_1\geq0=c v_0 \qquad\text{on } \partial  \mathcal  C_{\theta_0}\cap B_{r_0}(0),$$ and
$$ \sM^- u_1\leq 0=\sM^- (c v_0) \qquad\text{in } \operatorname{int}\!\left(\mathcal C_{\theta_0}\right)\cap B_{r_0}(0),$$
the comparison principle implies
$$u_1\geq c v_0  \qquad\text{in }  \mathcal  C_{\theta_0}\cap B_{r_0}(0). $$
Finally, by Lemma~\ref{Puccisolconeboundarylem}, the desired inequality follows. 
  \end{proof}
  The next two lemmas are about boundary behavior of the limit functions $u_i$.       
\begin{lemma}\label{u_iksuperatcornerle}
Assume that $S_i$ has an angle $\theta_0\in(0,\pi]$ at
$x_0\in\partial S_i\cap\Omega$.
Let $\alpha=\alpha(\cdot,\lambda,\Lambda)$ be defined as in
Theorem~\ref{Puccisolconesthm}. Then there exists $0<\delta_0<\theta_0$ such that, for every
$0<\delta<\delta_0$, there exist a sequence of regular points
$x_k\in\partial S_i\cap\Omega$ and a sequence of tangent balls
$B_{s_k}(p_k)\subset S_i$ such that
\[
x_k\in\partial B_{s_k}(p_k),
\qquad
|x_k-x_0|\leq Cs_k,
\qquad
s_k\to0
\quad\text{as }k\to\infty,
\]
for some $C>0$, and
\begin{equation}\label{u_iksuperatcornerle:main1}
u_i(x)\ge
c_\delta\,s_k^{\alpha_\delta-1}
d\bigl(x,\partial B_{s_k}(p_k)\bigr)
\qquad
\text{for all }x\in B_{s_k}(p_k),
\end{equation}
where $c_\delta>0$ depends on $\delta$, $\theta_0$, $\lambda$,  $\Lambda$ and  $u_i$, and
\[
\alpha_\delta:=\alpha(\theta_0-\delta,\lambda,\Lambda).
\]
 Moreover, if the free boundary near $x_0$ consists of two branches $\Gamma_1$ and $\Gamma_2$ meeting only at $x_0$, then the sequence $\{x_k\}$ can be
chosen on either branch.

\end{lemma}    
  \begin{proof}
  Choose $0<\delta_0<\theta_0/2$ sufficiently small, and fix
$0<\delta<\delta_0$. Then there exist
$r_\delta>0$ and two cones
$\mathcal C_{\theta_0-\delta}$ and
$\mathcal C_{\theta_0+\delta}$, with common vertex
$x_0$ and opening angles $\theta_0-\delta$ and
$\theta_0+\delta$, respectively, such that
\begin{equation}\label{u_iksuperatcornerle:conetrapping}
\operatorname{int}\mathcal C_{\theta_0-\delta}
\cap B_{2r_\delta}(x_0)
\subset S_i\cap B_{2r_\delta}(x_0)
\subset
\operatorname{int}\mathcal C_{\theta_0+\delta}
\cap B_{2r_\delta}(x_0)
\subset\Omega.
\end{equation}
Let $t_k\in \partial \mathcal C_{\theta_0-\delta}\cap B_{\frac{r_\delta}{2}}(x_0)$, $t_k\neq x_0$,  be a sequence of points converging to $x_0$ as $k\to\infty$, and set 
  $$r_k:=|t_k-x_0|,\qquad R_k:=r_k\min\left\{1,\tan\left(\frac{\theta_0-\delta_0}{2}\right)\right\}.$$
  Then,  there exist balls $B_{R_k}(y_k)\subset \mathcal C_{\theta_0-\delta}\cap B_{2r_\delta}(x_0)$ such that 
  $t_k\in \partial B_{R_k}(y_k).$
  
 Consider polar coordinates $(\rho,\theta)$ centered at $x_0$. 
 By rotating the centers $y_k$ around $x_0$ outward from the corresponding side of the
inner cone until the balls first touch $\partial S_i$, we obtain a sequence of points
$x_k\in\partial S_i\cap\Omega$ and balls $B_{R_k}(z_k)\subset S_i$ tangent to
$\partial S_i$ at $x_k$.
Since $S_i$ has an interior tangent ball at $x_k$, the asymptotic cone
at $x_k$ has opening $\pi$; hence $x_k$ is regular.
 Moreover, 
 \begin{equation}\label{u_iksuperatcornerle:eq1}
  |z_k-x_0|=|y_k-x_0|\geq R_k,
  \end{equation}
  and 
 \begin{equation}\label{u_iksuperatcornerle:eq1_bislast}
 \begin{split}
|x_k-x_0|
&\le |x_k-z_k|+|z_k-x_0|\\
&=R_k+|y_k-x_0|\\
&\le R_k+|y_k-t_k|+|t_k-x_0|\\
&=2R_k+r_k\\
&\le 3r_k.
\end{split}
 \end{equation}
  In particular, $x_k\to x_0$ as $k\to\infty$. By choosing the centers of the balls on either side of the inner cone, the sequence 
$\{x_k\}$ can be chosen on either $\Gamma_1$ or $\Gamma_2$.

By Lemma \ref{susolution-tangentballlem}, there exists a universal constant
$C>0$ such that
\begin{equation}\label{u_iksuperatcornerle:eq2}u_i(x)\geq \frac{Cm_k}{R_k}d(x,\partial B_{R_k}(z_k)),
\end{equation}
for any $x\in B_{R_k}(z_k)\setminus B_{\frac{R_k}{2}}(z_k)$, where
$$m_k:=\min_{\partial B_{\frac{R_k}{2}}(z_k)}u_i>0.$$
Let us estimate $m_k$. 
 For $x \in \overline{B}_{\frac{R_k}{2}}(z_k)$, by \eqref{u_iksuperatcornerle:eq1} we have
\[
\rho(x) = |x - x_0| \ge \frac{R_k}{2}.
\] 

By \eqref{u_iksuperatcornerle:conetrapping}, the angle through which $y_k$ must be rotated before the corresponding ball first touches $\partial S_i$,
is at most $2\delta$, for $k$ sufficiently large.
   Since $|y_k-x_0|\leq 2 r_k$, it follows that 
$ |z_k-y_k|\le 4\delta r_k$. 
Moreover, 
$
R_k=c_0r_k,$ with $
c_0:=\min\left\{1,
\tan\left(\frac{\theta_0-\delta_0}{2}\right)\right\}. 
$
Thus, by choosing $\delta_0>0$ sufficiently small, for 
$0<\delta<\delta_0$, we may assume that
\[
|z_k-y_k|\le \frac{R_k}{4}.
\]
 Since, in addition,  $d\bigl(y_k,\partial\mathcal C_{\theta_0-\delta}\bigr)=R_k$,  we have 
\[
d\bigl(x, \partial \mathcal C_{\theta_0 - \delta}\bigr) \ge \frac{R_k}{4},
\]
for all $x \in \overline{B}_{\frac{R_k}{2}}(z_k)$. Hence, by Lemma~\ref{lemmadecayoncones},
\[
m_k \ge c_\delta\, R_k^{\alpha_\delta},
\]
with $c_\delta>0$ depending on $\delta$, $\theta_0$, $\lambda$, $\Lambda$ and  $u_i$. Combining this estimate on $m_k$ with \eqref{u_iksuperatcornerle:eq2}, we obtain 
\begin{equation}\label{u_iksuperatcornerle:new}
u_i(x) \ge c_\delta\, R_k^{\alpha_\delta - 1}
\, d\bigl(x,\partial B_{R_k}(z_k)\bigr),
\end{equation} 
for $x \in B_{R_k}(z_k)\setminus  B_{\frac{R_k}{2}}(z_k)$. 

Define
$$s_k:=\frac{R_k}{4},\qquad p_k:=x_k+\frac{R_k}{4}\frac{z_k-x_k}{|z_k-x_k|}.$$
Then $s_k\to0$ as $k\to\infty$, 
and by \eqref{u_iksuperatcornerle:eq1_bislast},
$$|x_k-x_0|\leq 3r_k=\frac{3R_k}{c_0}=\frac{12s _k}{c_0}.$$ Moreover, 
$$B_{s_k}(p_k)\subset B_{R_k}(z_k)\setminus  B_{\frac{R_k}{2}}(z_k),\qquad x_k\in \partial B_{s_k}(p_k),$$ 
and,  by \eqref{u_iksuperatcornerle:new}, for $x\in B_{s_k}(p_k)$,
$$u_i(x) \ge c_\delta\, (4s_k)^{\alpha_\delta - 1}
\, d\bigl(x,\partial B_{R_k}(z_k)\bigr)\geq  c_\delta\, (4s_k)^{\alpha_\delta - 1}
\, d\bigl(x,\partial B_{s_k}(p_k)\bigr),$$
from which estimate \eqref{u_iksuperatcornerle:main1} follows.

This concludes the proof.
   \end{proof} 
\begin{lemma}\label{u_iksuperratcornerle}
Assume that $S_i$ has an angle $\theta_0 \in [0,\pi)$ at 
$x_0 \in \partial S_i \cap \Omega$. 
Let $\alpha = \alpha(\cdot,\lambda,\Lambda)$ be as defined in 
Theorem~\ref{Puccisolconesthm}. 
Then, for every  $0<\delta<\pi-\theta_0$, there exists $r_\delta \in (0,R)$ such that, 
for all $0 < r < r_\delta$ and all $x \in B_r(x_0)$,
\begin{equation}\label{u_iksuberatcornerle:maineq}
u_i(x) \le C_\delta\, r^{\beta_\delta - 1} d(x,\partial S_i),
\end{equation}
where $C_\delta>0$ depends on $\delta$, $\theta_0$, $\lambda$, $\Lambda$ and  $u_i$, and
\[
\beta_\delta := \alpha(\theta_0 + \delta,\lambda,\Lambda).
\]
\end{lemma}

\begin{proof}
Fix $0<\delta<\pi-\theta_0$.
If $\theta_0>0$, there exist $0<r_\delta<R$ and
a cone $\mathcal C_{\theta_0+\delta}$ with vertex
at $x_0$ and opening $\theta_0+\delta$ such that
\begin{equation}\label{u_iksuberatcornerle:eq1}
S_i\cap B_{10r_\delta}(x_0)
\subset \operatorname{int}\!\left(
\mathcal C_{\theta_0+\delta}\right)
\cap B_{10r_\delta}(x_0)
\subset B_{10r_\delta}(x_0)\subset\Omega.
\end{equation}
The same inclusion holds if $\theta_0=0$ and
the asymptotic cone is a half-line.
If $\theta_0=0$ and the asymptotic cone is a line,
then, in a sufficiently small neighborhood of $x_0$,
$S_i$ is contained in the union of two oppositely
oriented cones of opening $\delta$.
In this case, the cone comparison argument below
can be applied separately in each of the two cones.

Consider polar coordinates $(\rho,\theta)$ centered at $x_0$.  
Fix $0<r<r_\delta$ and let $x\in S_i\cap B_{r}(x_0)$. Let  $\hat x\in \partial S_i$ be a point where $x$ realizes the distance from $\partial S_i$. Then 
$$d(x,\partial S_i)=|x-\hat x|\leq |x-x_0|\leq r<r_{\delta}<R,$$
and by Theorem~\ref{main theorem5-old}, there exists a ball 
$B_{r}(z)$ exterior to $S_i$ and tangent to $\partial S_i$ at $\hat x$. 
Since 
$$|z-x_0|\leq |z-\hat x|+|\hat x-x|+|x-x_0|\leq 3r, $$ we have 
 \begin{equation}\label{u_iksuberatcornerle:eq2} B_{2r}(z)\subset  B_{5r}(x_0)\subset   B_{5r_\delta}(x_0)\subset \Omega.
 \end{equation}
In particular,  the function $u_i$, extended by zero outside $S_i$, satisfies in the viscosity sense
 \begin{equation*}\begin{cases}\sM^- u_i\geq 0&\text{in }B_{2r}(z)\setminus B_{r}(z)\\
 u_i=0&\text{on }\partial  B_{r}(z).
 \end{cases}
 \end{equation*}
Hence, by Lemma~\ref{subsolution-tangentballlem}, there exists a universal constant $C>0$ such that 
if $r \le |y-z| \le 2r$, then
  \[
   u_i(y)\le \frac{CM}{r}d(y,\partial B_{r}(z)),\qquad M:=\max_{\partial B_{2r}(z)}u_i.
  \]
 Evaluating at $y=x$ yields
 \begin{equation}\label{u_iksuberatcornerle:eq3}u_i(x)\le \frac{CM}{r}d(x,\partial S_i).
 \end{equation}   
 It remains to estimate $M$.  
By \eqref{u_iksuberatcornerle:eq1}, 
the function $u_i$, extended by zero outside $S_i$, satisfies in the viscosity sense
\begin{equation*}\begin{cases}\sM^- u_i\geq 0&\text{in }
\operatorname{int}\!\left(\mathcal C_{\theta_0+\delta}\right)\cap B_{10r_\delta}(x_0)\\
 u_i=0&\text{on }\partial \mathcal C_{\theta_0+\delta}\cap B_{10r_\delta}(x_0).
 \end{cases}
 \end{equation*}
Therefore, by  Lemma \ref{lemmadecayoncones}, for  $y\in\mathcal C_{\theta_0+\delta}\cap \overline{B_{5r_\delta}(x_0)}$, 
$$u_i(y)\leq  C_\delta\rho^{\beta_\delta-1}d(y,\partial \mathcal C_{\theta_0+\delta}),$$
for some $C_\delta>0$ depending on $\delta$, $\theta_0$, $\lambda$, $\Lambda$ and  $u_i$. 
Note that  for $y\in \partial B_{2r}(z)$ we have
\[
\rho(y)=|y-x_0|\leq |y-z|+|z-x_0|\le 5r,
\]
and
\[ 
d(y,\partial \mathcal C_{\theta_0+\delta})
\le |y-x_0|=\rho(y).
\]
Since, by \eqref{u_iksuberatcornerle:eq1} and 
  \eqref{u_iksuberatcornerle:eq2}, we have 
$$S_i\cap\partial B_{2r}(z)\subset S_i\cap \overline{B_{5 r_\delta}(x_0)}\subset 
\operatorname{int}\!\left(\mathcal C_{\theta_0+\delta}\right)\cap\overline{ B_{5 r_\delta}(x_0)},$$
  we infer that 
  $$M=\max_{\partial B_{2r}(z)}u_i=\max_{S_i\cap\partial B_{2r}(z)}u_i\leq \sup_{S_i\cap\partial B_{2r}(z)} C_\delta\rho^{\beta_\delta-1}d(y,\partial \mathcal C_{\theta_0+\delta})\le C_\delta r^{\beta_\delta}. $$
 Combining this estimate with \eqref{u_iksuberatcornerle:eq3} gives \eqref{u_iksuberatcornerle:maineq} and completes the proof of the lemma. 
  \end{proof}
  

\section{Proof of Theorem \ref{singularsetthm}}
\label{singularsetthm:sec}
In this section, we prove that the set of singular points
in $\Omega_R$ is finite and, consequently, that the set of
regular points in $\Omega_R$ is relatively open in the
free boundary and locally a $C^1$ curve.
 As a preliminary step, we prove the continuity of the limiting functions up to the boundary of $\Omega$, as stated in Proposition~\ref{continuityuptotheboundary:prop}.

\subsection{Proof of Proposition \ref{continuityuptotheboundary:prop}}
\begin{proof} 
Fix $i\in\{1,\ldots,K\}$ and $x_0\in\partial\Omega$. Let $\{x_n\}\subset\Omega$ be a sequence such that $x_n\to x_0$. We need to prove that
\begin{equation}\label{conti-boundary:eq1}
\lim_{n\to\infty}u_i(x_n)=f_i(x_0).
\end{equation}

 Let
$\Phi_i\in C^2(\Omega)\cap C(\overline{\Omega})$ solve
\[
\begin{cases}
\mathcal{M}^-(\Phi_i)=0 & \text{in }\Omega\\
\Phi_i=f_i & \text{on }\partial\Omega.
\end{cases}
\]
Since $\mathcal{M}^-(u_i^\varepsilon)\ge 0$ in $\Omega$ and
$u_i^\varepsilon=f_i$ on $\partial\Omega$, the comparison principle yields
\[
u_i^\varepsilon\le \Phi_i
\qquad\text{in }\Omega.
\]
Passing to the limit,
\begin{equation}\label{r_ilephi-boundarycont:prop}
0\le u_i\le \Phi_i
\qquad\text{in }\Omega.
\end{equation}
First, assume that $f_i(x_0)=0$. Then, by continuity of $\Phi_i$ up to the boundary,
\[
0\le \limsup_{n\to\infty}u_i(x_n)
\le \lim_{n\to\infty}\Phi_i(x_n)
=f_i(x_0)=0.
\]
Therefore \eqref{conti-boundary:eq1} holds.

Next, assume that $f_i(x_0)>0$. Set
$ 
\tau:=f_i(x_0)/2.
$
By continuity of $f_i$, there exists $\rho_0>0$ such that
\[
f_i\ge\tau
\qquad\text{on }(\partial\Omega)_{\le R}\cap B_{\rho_0}(x_0).
\]
By the separation assumption on the boundary data
\eqref{f_i-f_j_disjointsupport}, there exists $\eta_\tau>0$
such that, for every $j\neq i$,
\[
d\left(
\{f_i\ge\tau\},\operatorname{supp}f_j
\right)\ge R+\eta_\tau.
\]
Shrinking $\rho_0$ if necessary, we may assume that
\[
d\bigl(x,\operatorname{supp}f_j\bigr)
>R+\frac{\eta_\tau}{2}
\]
for every $x\in B_{\rho_0}(x_0)$ and every $j\neq i$.

Choose $0<r<\eta_\tau/2$ and define
\[
D_r:=
\left\{
x\in\Omega\cap B_{\rho_0}(x_0):
d(x,\partial\Omega)>r
\right\},
\]
together with
\[
\underline u^\eps_{i,r}(x):=\inf_{B_r(x)}u^\eps_i,
\qquad
\overline u^\eps_{j,R+r}(x):=
\sup_{B_{R+r}(x)}u^\eps_j,
\qquad j\neq i,
\]
where we make explicit the dependence on $r$ and $R$.  
If $x\in D_r$, then $B_r(x)\subset\Omega$. 
Moreover,
\[
d(x,\operatorname{supp}f_j)
>R+\frac{\eta_\tau}{2}>R+r,\qquad j\neq i.
\]
Since, in addition, $B_{R+r}(x)$ is contained in the interior of $\Omega\cup (\partial\Omega)_{\leq R}$, we have  $ d(x,\partial A^j)>R+r$, $j\neq i$, with $A^j$ defined in \eqref{Aset}. 
Therefore, arguing as in the proof of
Theorem~\ref{sharpinterface:thm}, we obtain
\[
\mathcal M^-\left(
\underline u^\eps_{i,r}
-\sum_{j\neq i}\overline u^\eps_{j,R+r}
\right)\le0
\qquad\text{in }D_r
\]
in the viscosity sense. Since $D_r$ exhausts
$\Omega\cap B_{\rho_0}(x_0)$ as $r\to0^+$, and  
$ 
\underline{u}^\eps_{i,r}\to u^\eps_i
$,  $
\overline{u}^\eps_{j,R+r}\to \overline{u}^\eps_{j,R}
$
locally uniformly, the stability of viscosity
inequalities gives
\[
\mathcal M^-\left(
u^\eps_i-\sum_{j\neq i}\overline u^\eps_{j,R}
\right)\le0
\qquad\text{in }\Omega\cap B_{\rho_0}(x_0).
\]

Set $ D:=\Omega\cap B_{\rho_0}(x_0)$ 
and let $v\in C(\overline D)$ be the viscosity solution of
\[
\begin{cases}
\mathcal M^-(v)=0 & \text{in }D\\
v=g & \text{on }\partial D,
\end{cases}
\]
where $g\in C(\partial D)$ is chosen so that, for a fixed $\delta>0$, 
\[
g\le f_i-\delta
\quad\text{on }\partial\Omega\cap B_{\rho_0}(x_0),
\qquad g=f_i-\delta
\quad\text{on }\partial\Omega\cap B_{\frac{\rho_0}{2}}(x_0),
\]
and
\[
g\le
-\sum_{j\neq i}\sup_{(\partial\Omega)_{\leq R}}f_j
\qquad\text{on }\Omega\cap\partial B_{\rho_0}(x_0).
\]
On $\partial\Omega\cap B_{\rho_0}(x_0)$, we have $u^\eps_i=f_i.$ 
 By the proof of Corollary~4.7 in \cite{ChPaTo26}, for every $j\neq i$,
$u_j^\eps\to0$ uniformly in 
$ \{y\in\Omega:d(y,\operatorname{supp}f_i)\le R\}$ .
Therefore, 
$\overline u^\eps_{j,R}(x)\to0$
 uniformly for $x\in\partial\Omega\cap B_{\rho_0}(x_0)$.
In particular, for $\eps>0$ sufficiently small,
$$ 
\sum_{j\neq i}\overline u^\eps_{j,R}\leq \delta
\qquad\text{on } \partial\Omega\cap B_{\rho_0}(x_0).
$$
Hence
\[
u^\eps_i-\sum_{j\neq i}\overline u^\eps_{j,R}
\geq f_i-\delta\ge g
\qquad\text{on }\partial\Omega\cap B_{\rho_0}(x_0).
\]

On the other hand, since $0\le \overline u^\eps_{j,R}\le \sup_{(\partial\Omega)_{\leq R}}f_j$ in $\Omega$,
we have on $\Omega\cap\partial B_{\rho_0}(x_0)$
\[
u^\eps_i-\sum_{j\neq i}\overline u^\eps_{j,R}
\ge
-\sum_{j\neq i}\sup_{(\partial\Omega)_{\leq R}}f_j
\ge g.
\]
Therefore,
\[
u_i^\eps-\sum_{j\neq i}\overline u^\eps_{j,R}\ge v
\qquad\text{on }\partial D.
\]
 By the comparison principle,
\[
u^\eps_i\geq u^\eps_i-\sum_{j\neq i}\overline u^\eps_{j,R}\ge v
\qquad\text{in }D.
\]
Passing to the limit as $\eps\to0^+$ yields
\[
u_i\ge v
\qquad\text{in }D.
\]
Hence
\[
\liminf_{n\to\infty}u_i(x_n)
\ge
\lim_{n\to\infty}v(x_n)
=g(x_0)
=f_i(x_0)-\delta.
\]
Sending $\delta\to0^+$, we obtain 
\[
\liminf_{n\to\infty}u_i(x_n)
\ge
f_i(x_0).
\]
On the other hand, by \eqref{r_ilephi-boundarycont:prop},
\[
\limsup_{n\to\infty}u_i(x_n)
\le
\lim_{n\to\infty}\Phi_i(x_n)
=f_i(x_0).
\]
Together with the previous lower bound, this proves
\eqref{conti-boundary:eq1} and completes the proof of the proposition.
\end{proof}

 \subsection{The singular set  in $\Omega_R$.}

 \begin{lemma}\label{finitecomlemma}
 The sets $S_i$, $i=1,\ldots,K$, have finitely many connected components,  and the closure of each of them intersects $\{f_i>0\}\cap\partial\Omega$.
 \end{lemma}
 \begin{proof}
 Let $S_i^j$ denote the connected components of $S_i$. We first observe that
each $\overline{ S_i^j}$ must intersect $\{f_i>0\}\cap \partial \Omega$.
Indeed, suppose by contradiction that 
\[
\overline{S_i^j}\cap\bigl(\{f_i>0\}\cap\partial\Omega\bigr)=\emptyset.
\]
 Then 
 \[
\sM^- u_i = 0 \quad \text{in } S_i^j, 
\qquad 
u_i = 0 \quad \text{on } \partial S_i^j.
\]
 By the maximum principle, it follows that $u_i = 0$ in $S_i^j$, which contradicts the definition of $S_i^j$.

Since, by Proposition~\ref{continuityuptotheboundary:prop}, $u_i$ is continuous in
$\overline{\Omega}$, each $S_i^j$ must reach an entire connected component of
$\{f_i>0\}\cap\partial\Omega$. 
Therefore, by assumption~\eqref{disjointsupportsf_i:ass}, $S_i$ has finitely many
connected components.
  \end{proof}

The following lemma is used without proof in
\cite{CL2}, where the domain is assumed to be
simply connected. Here, we provide a proof without this additional assumption.
\begin{lemma}\label{circulararclemma}
Assume $n=2$. Let $\{y_k\}$ be a sequence of
distinct singular points in $\partial S_j\cap\Omega_R$.
Suppose that, for every $k$, there exist two
distinct points $x_k^1,x_k^2\in\partial S_i$,
with $i\neq j$, belonging to the boundary of
the same connected component of $S_i$ and
satisfying
\[
|x_k^1-y_k|=|x_k^2-y_k|=R,
\qquad
|x_k^1-x_k^2|<\sqrt{2}R.
\]
Then, for all but finitely many $k$,  the smaller arc $A_k$ of
$\partial B_R(y_k)$ connecting $x_k^1$ and
$x_k^2$ is contained in $\partial S_i\cap\Omega$.
\end{lemma}

\begin{figure}[ht]
\centering
\includegraphics[width=0.5\textwidth]{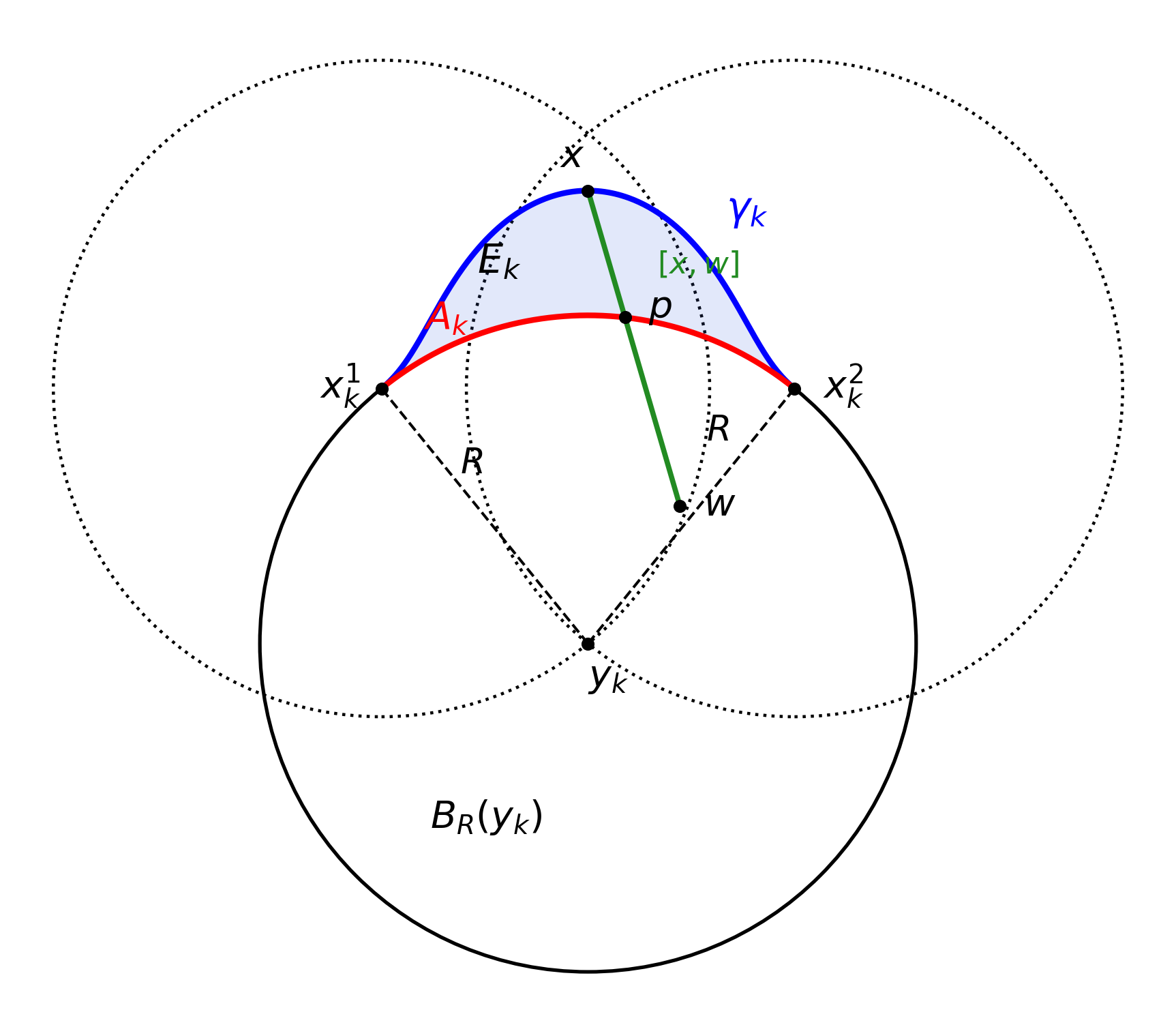}
\caption{A hypothetical configuration in which
the free boundary detaches from the circular arc
$A_k$. The dotted circles have radius $R$ and are centered at $x_k^1$ and $x_k^2$.}
\label{fig:arc-contradiction}
\end{figure}

\begin{proof}
The idea of the proof is to show that each bounded
region arising from a detachment of the free boundary
from the circular arc contains a hole of $\Omega$.
Since $\Omega$ has only finitely many holes,
infinitely many such detachments are impossible.

Suppose, by contradiction, that there are infinitely
many indices $k$ for which
\[
A_k\not\subset\partial S_i\cap\Omega.
\]
Passing to a subsequence and relabeling, we may
assume that this holds for every $k$.
By Lemma~\ref{finitecomlemma}, passing to a further
subsequence if necessary, we may assume that
\[
y_k\in\partial S_j^1,\qquad
x_k^1,x_k^2\in\partial S_i^1,
\]
where $S_j^1$ and $S_i^1$ are fixed connected
components of $S_j$ and $S_i$, respectively.

Since $y_k\in\Omega_R$, we have
$\overline{B_R(y_k)}\subset\Omega$.
Moreover, the condition $|x_k^1-x_k^2|<\sqrt{2}R$
implies that the angular opening of $A_k$ is less
than $\pi/2$. In particular,
\begin{equation}\label{arcinclusion:eq}
A_k\subset B_R(x_k^1)\cup B_R(x_k^2).
\end{equation}

We first observe that the distance-realizing
segments $L_k^m:=[y_k,x_k^m]$, $m=1,2$,
cannot intersect in their interiors. Indeed, if
$L_k^m$ and $L_l^n$, with $k\neq l$, intersect
transversally at a point $p$, then
\[
\begin{split}
|y_k-x_l^n|+|y_l-x_k^m|
&<|y_k-p|+|p-x_l^n|+|y_l-p|+|p-x_k^m|=2R,
\end{split}
\]
contradicting the separation property, which guarantees
that $|y_k-x_l^n|+|y_l-x_k^m|\geq 2R$.
The segments cannot overlap either, since they
both have length $R$, the separation property
holds, and $y_k\neq y_l$.

Let $U$ be the connected component of
$\mathbb R^2\setminus\overline{S_i^1}$ containing
$S_j^1$. By the separation property, the curve $L_k^1\cup L_k^2$, except for its endpoints
$x_k^1$ and $x_k^2$, is contained in $U$.
Since $\overline{S_i^1}$ is connected, 
the crosscut theorem (a consequence of the Jordan
curve theorem)  implies that
this curve divides
$U$ into exactly two regions. Let $F_k$ denote the region
containing the interior of the smaller circular
sector corresponding to $A_k$, and let $G_k$
denote the other region.

By construction, $S_i^1$ lies outside $F_k$.
Moreover, by \eqref{arcinclusion:eq}, the smaller
circular sector, except for its vertex, is contained
in $B_R(x_k^1)\cup B_R(x_k^2)$.
Hence, by the separation property, $S_j^1$
cannot approach $y_k$ from within this sector.
By connectedness, we conclude that $S_j^1\subset G_k$.

We claim that the regions $F_k$ are pairwise
disjoint. Indeed, for $l\neq k$, since
$y_l\in\partial S_j^1$ and the distance-realizing
segments do not intersect in their interiors,
the curve $L_l^1\cup L_l^2$, except for
its endpoints, is contained in $G_k$.
Similarly, the curve  $L_k^1\cup L_k^2$,
except for its endpoints, is contained in $G_l$.
Consequently, $F_k$ does not intersect
$L_l^1\cup L_l^2$ and, since $y_k\in G_l$
and $y_k\in\partial F_k$, we have $F_k\subset G_l$.
In particular,
\[
F_k\cap F_l=\emptyset,\qquad k\neq l.
\]

We distinguish two cases according to whether
$F_k$ is bounded or unbounded.

Suppose first that $F_k$ is bounded.
Let $\gamma_k:=\partial F_k\cap\partial S_i^1$
and define
\[
E_k:=F_k\setminus\overline{B_R(y_k)}.
\]
Thus, $E_k$ is the open region enclosed between
$A_k$ and the portions of $\gamma_k$ that detach
from $A_k$ (see Figure~\ref{fig:arc-contradiction}).
In particular, $\partial E_k\subset A_k\cup\gamma_k,$
and the regions $E_k$ are pairwise disjoint.

We next claim that each $E_k$ contains a hole of
$\Omega$.

Since $A_k\not\subset\partial S_i$ and
$\overline{B_R(y_k)}\Subset\Omega$, we have
$(\partial E_k\setminus A_k)\cap\Omega\neq\emptyset$.
 Choose a point $x\in(\partial E_k\setminus A_k)\cap\Omega$
at which $E_k$ admits an interior tangent ball
$B_r(z)$, and set $e:=(z-x)/r$.
We may choose a realizing point $w\in\partial C_i$
(recall the definition of $C_i$ in \eqref{C_idef})
such that
\[
|x-w|=R,\qquad (w-x)\cdot e\geq0.
\]
Indeed, let $s_h\in S_i^1$ converge to $x$ and
let $q_h=s_h+t_he$ be the first point at which
the ray starting at $s_h$ in the direction $e$
meets $\partial S_i^1$. Since $x+te\in B_r(z)\subset E_k$ for every
$t\in(0,r)$ and $s_h\to x$, we have
$s_h+te\in E_k$ for sufficiently large $h$.
Since $E_k\cap S_i^1=\emptyset$, it follows
that $0<t_h<t$. By the arbitrariness of $t$,
we conclude that $t_h\to0$.
By Theorem~\ref{sharpinterface:thm}, there exists
a realizing point $w_h\in\partial C_i$ at $q_h$.
By the separation property,
\[
R^2\leq |s_h-w_h|^2
=R^2+2t_h(w_h-q_h)\cdot e+t_h^2.
\]
Passing to a subsequence with $w_h\to w$, we obtain
$|x-w|=R$ and $(w-x)\cdot e\geq0$.

Set $\nu:=(w-x)/R$. Since $\nu\cdot e\geq0$,
the direction $e+\nu$ points into both
$B_r(z)$ and $B_R(w)$. More precisely, for
$t>0$ sufficiently small,
\[
x+t(e+\nu)\in B_r(z)\cap B_R(w).
\]
Thus, $B_R(w)$ intersects $E_k$ arbitrarily
close to $x$.

Since $A_k$ is closed and $x\notin A_k$,
we may choose $\delta>0$ sufficiently small that
\[
\partial E_k\cap B_\delta(x)\subset\partial S_i^1.
\]
By the separation property,
$B_R(w)\cap\partial S_i^1=\emptyset$.
Hence, the connected set $B_R(w)\cap B_\delta(x)$
intersects $E_k$ but not its boundary.
Consequently,
\[
B_R(w)\cap B_\delta(x)\subset E_k,
\]
which implies that the segment $(x,w]$ initially
enters $E_k$.

Suppose that $w\notin E_k$.
By the separation property, the segment $(x,w]$
cannot intersect $\partial S_i$ and must therefore
exit $E_k$ through a point $p\in A_k$.
Since the segment reaches $p$ from outside
$B_R(y_k)$, we have
\[
(w-p)\cdot(p-y_k)\leq0.
\]
Moreover, $|w-p|<R$, and hence
\[
\begin{split}
|w-y_k|^2
&=|w-p|^2+R^2+2(w-p)\cdot(p-y_k)\\
&\leq |w-p|^2+R^2<2R^2.
\end{split}
\]

Let $z_0\in A_k$ be such that
\[
|w-z_0|=\min_{z\in A_k}|w-z|.
\]
Since $|w-z_0|\leq |w-p|<R$ and, by the separation
property, $|w-x_k^m|\geq R$, $m=1,2$, $z_0$ cannot
coincide with either $x_k^1$ or $x_k^2$.
Thus $z_0$ is an interior minimum point of the
distance function along $A_k$. Consequently,
$w-y_k$ and $z_0-y_k$ have the same direction, and
\[
z_0-y_k=R\frac{w-y_k}{|w-y_k|}.
\]
Notice that $w\neq y_k$, since $|x-y_k|>R$.

Since the angular opening of $A_k$ is less than
$\pi/2$, for some $m\in\{1,2\}$, the angle
$\varphi$ between $z_0-y_k$ and $x_k^m-y_k$
satisfies $\varphi<\pi/4$.

Setting $d:=|w-y_k|<\sqrt{2}R$, we obtain
\[
\begin{split}
|w-x_k^m|^2
&=|(w-y_k)-(x_k^m-y_k)|^2\\
&=d^2+R^2-2dR\cos\varphi\\
&\leq R^2+d(d-\sqrt{2}R)\\
&<R^2,
\end{split}
\]
contradicting the separation property.
Thus $w\in E_k$.

Since $w\in E_k\cap\partial C_i$ and $E_k$ is open,
$E_k$ contains points of a competing population.
By \eqref{arcinclusion:eq} and the separation
property, the closure of any competing component
cannot intersect $A_k$ or the portions of
$\partial S_i^1$ bounding $E_k$.
It follows that $E_k$ contains the closure of a
connected component of a competing population in
$\Omega\cup(\partial\Omega)_{\leq R}$.
If this component is contained in $\Omega$, then,
by Lemma~\ref{finitecomlemma}, its closure intersects
$\partial\Omega$.
In either case, since $E_k$ is open and $\Omega$
is Lipschitz, we conclude that
$E_k$ intersects $\mathbb R^2\setminus\overline{\Omega}$.
Moreover, since $E_k$ is bounded and
$\partial E_k\subset A_k\cup\gamma_k
\subset\overline{\Omega}$,
it must contain a hole of $\Omega$.

Suppose next that $F_k$ is unbounded.
Since the regions $F_k$ are pairwise disjoint
and their boundaries are bounded, at most one
of them can be unbounded.

Combining the two cases, we obtain, for all but
at most one index $k$, bounded regions $E_k$
that are pairwise disjoint, each containing a
hole of $\Omega$. Consequently, $\Omega$ must
have infinitely many holes.

This contradicts the Lipschitz regularity of
$\partial\Omega$, which, together with its compactness,
implies that $\mathbb R^2\setminus\overline{\Omega}$
has only finitely many connected components.

Hence, for all but finitely many $k$, we have
$$
A_k\subset\partial S_i\cap\Omega.
$$
This concludes the proof.
\end{proof}

We are now ready to prove that, in dimension two,
the singular set in $\Omega_R$ is discrete.
 \begin{lemma}\label{isolatedsingularlemma}
 Assume $n=2$. Then, the set of singular points of $\Omega_R$ has no limit points in $\Omega$.
\end{lemma}
\begin{proof}
Suppose by contradiction that there exists a sequence $\{y_k\}_k$ of distinct singular points in $\Omega_R$ such that $y_k\to y\in\Omega$ as $k\to\infty$.
By Lemma~\ref{finitecomlemma}, each set $S_i$, $i=1,\ldots,K$, has finitely many connected components. Hence, up to passing to a subsequence, we may assume that the sequence $\{y_k\}$ lies on the boundary of the same connected component of one of the sets $S_j$, for some $j$. 
We denote this component by $S_j^1$.

 Suppose that there exists $\theta_{\max} < \pi$ such that $S_j^1$ has an angle $\theta_k$ less than or equal to $\theta_{\max}$ at $y_k$ for infinitely many $k$. Then, since the limit point $y$ is in $\Omega$,  after finitely many such singular points, the set $S_j^1$ would become an island in $\Omega$, that is, $ S_j^1 \Subset \Omega$, 
and therefore would not reach the boundary $\partial\Omega$, contradicting Lemma~\ref{finitecomlemma}. 
Therefore, $\theta_k\to\pi$ as $k\to\infty$. In particular, there exists
$\bar k$ such that, for every $k\ge\bar k$, if $x_k^1,x_k^2\in\partial  C_j$
are two points at which $y_k$ realizes the distance $R$ from $C_j$ (recall the definition of $C_j$ in \eqref{C_idef}), then
\[
|x_k^1-x_k^2|<R.
\]
Since $y_k\in\Omega_R$, we have
$ \overline B_R(y_k)\subset\Omega,$ and hence $x_k^1,x_k^2\in\Omega$. 

First, suppose that, for infinitely many $k\geq\bar k$,
the points $x_k^1$ and $x_k^2$ belong to the boundary
of the same connected component of $S_i$, for some
$i\neq j$. Then, by Lemma~\ref{circulararclemma},
for all but finitely many such $k$, the smaller arc
of $\partial B_R(y_k)$ connecting $x_k^1$ and $x_k^2$
is contained in $\partial S_i\cap\Omega$.


Fix such an index $k$ and choose a regular point
$x_0$ in the interior of this arc. Then $x_0$ realizes the distance $R$ from $C_i$
at $y_k$.  In particular, we must have
\begin{equation}\label{isolatedsingularlemma:eq1}
d(x_0,\operatorname{supp} f_l) > R \quad \text{for } l \neq i,
\qquad\text{and}\qquad
d(x_0,S_l) > R \quad \text{for } l \neq i,j,
\end{equation}
otherwise $x_0$ would realize the distance from $C_i$ at more than one point.  

 Let $B_\sigma(z_0)$ be an interior ball tangent to $\partial S_i$ at $x_0$, that is,
\[
B_\sigma(z_0) \subset S_i,
\qquad
x_0 \in \partial B_\sigma(z_0).
\]
Since $x_0$ is an interior point of $\Omega$, and in view of \eqref{isolatedsingularlemma:eq1}, we may choose $\sigma > 0$ sufficiently small so that
\begin{equation}\label{isolatedsingularlemma:eq3}
\begin{split}
&B_{\sigma}(z_0) \subset \Omega_{\sigma}
:= \{x \in \Omega : d(x,\partial\Omega) > \sigma\}, \\
&B_\sigma(z_0) \subset A^l_{R+\sigma}
:= \{x \in A^l : d(x,\partial A^l) > R+\sigma\},
\qquad l \ne i, \\
&B_\sigma(z_0) \subset (S_l)_{R+\sigma}
:= \{x \in \Omega : d(x, S_l) > R+\sigma\},
\qquad l \neq i,j,
\end{split}
\end{equation}
where the sets $A^l$ are defined in \eqref{Aset}.

For $r \in \left(0,\frac{\sigma}{2}\right)$ and $x  \in \overline B_{\sigma}(z_0)$, define
\[
\underline u_i(x) := \inf_{B_r(x)} u_i,
\qquad\text{and}\qquad
\overline u_l(x) := \sup_{B_{R+r}(x)} u_l,
\quad l \neq i.
\]
Arguing as in the proof of Theorem~\ref{sharpinterface:thm}, we obtain
\[
\M^- \left(\underline{u}_i - \sum_{l \ne i} \overline{u}_l \right)
\le 0
\qquad \text{in } B_\sigma(z_0).
\]
By \eqref{isolatedsingularlemma:eq3}, the ball $ B_\sigma(z_0)$ is at distance larger than $R+r$ from the supports of $u_l$,  for $l\ne i,j$. 
Hence, $\overline u_l=0$   in $B_\sigma(z_0)$ for $l\neq i,j$. We therefore deduce that the function
$$v:=\underline{u}_i-\overline{u}_j$$ satisfies in the viscosity sense
 \begin{equation}\label{isolatedsingularlemma:eq4}
 \M^- \left(v\right)\le 0\qquad\text{in } B_\sigma(z_0). 
 \end{equation}     
 Observe that $\underline{u}_i$ and $\overline{u}_j$ have adjacent supports in $B_\sigma(z_0)$, with common boundary
\[
\Gamma := \{x \in B_\sigma(z_0) : d(x,\partial S_i) = r\}.
\]
Indeed, if $x\in B_\sigma(z_0)$ and $d(x,\partial S_i)>r$, then
$B_r(x)\subset S_i$, while, by the separation property,
$B_{R+r}(x)$ does not intersect the support of $u_j$.  Therefore, 
\begin{equation}\label{isolatedsingularlemma:eq6}
v = \underline{u}_i > 0,
\qquad\text{and}\qquad
\overline{u}_j = 0.
\end{equation}
If instead $x\in B_\sigma(z_0)$ and $d(x,\partial S_i)<r$, then
$B_r(x)$ reaches $\partial S_i$, and, by the sharp separation property given by Theorem \ref{sharpinterface:thm} and our choice of $\sigma$, 
$B_{R+r}(x)\cap S_j\neq\emptyset$. Therefore, 
\begin{equation}\label{isolatedsingularlemma:eq5}
v = -\overline{u}_j < 0,
\qquad\text{and}\qquad
\underline{u}_i = 0.
\end{equation}
 We will show that $\underline{u}_i$ grows at least linearly away from $\Gamma$, while $\overline{u}_j$ grows faster than linearly away from $\Gamma$. 

Let
\[
m := \inf_{B_{\frac{3\sigma}{4}}(z_0)} u_i.
\]
The constant $m$ is independent of $r$ and is positive since $\overline B_{\frac{3\sigma}{4}}(z_0)\subset S_i$.  For $r \in \left(0,\frac{\sigma}{2}\right)$, since the ball $B_{\frac{\sigma - r}{2}}(z_0)\subset S_i$ is at distance larger than $r$ from $\partial S_i$, we have
\begin{equation}\label{isolatedsingularlemma:eqnewcompsi:1}
\inf_{B_{\frac{\sigma - r}{2}}(z_0)} v
=
\inf_{B_{\frac{\sigma - r}{2}}(z_0)} \underline{u}_i
=
\inf_{B_{\frac{\sigma + r}{2}}(z_0)} u_i
\ge m.
\end{equation}
Let $\psi$ be the function defined by
\[
\psi(x)=\frac{m}{2^\gamma-1}\left(\frac{(\sigma-r)^\gamma}{|x-z_0|^\gamma}-1\right),
\]
 with $
\gamma\geq 
\max\left\{1,\frac{\Lambda-\lambda}{\lambda}\right\}
$. Then $\psi$ satisfies
 \[
\begin{cases}
\sM^-\psi\geq 0&\text{in }\R^2\setminus\{z_0\}\\
\psi= 0&\text{on }\partial B_{\sigma-r}(z_0)\\
\psi= m&\text{on }\partial B_{\frac{\sigma-r}{2}}(z_0), 
\end{cases}
\]
 see Lemma \ref{fondamentalsollem}. Since the ball $B_{\sigma - r}(z_0)$ is tangent to $\Gamma$ at the point
  $$x_0+re_0\in\partial B_{\sigma-r}(z_0)\cap \Gamma,\qquad e_0:=\frac{z_0-x_0}{|z_0-x_0|},$$ we have 
  \begin{equation}\label{isolatedsingularlemma:eq13}v(x_0+re_0)=\psi(x_0+re_0)=0.
  \end{equation}
  Denote
  $$A:=B_{\sigma}(z_0)\setminus \overline{B}_{\frac{\sigma-r}{2}}(z_0).$$
We will show that, for $r$ sufficiently small, 
\begin{equation}\label{isolatedsingularlemma:eqnewcompsi}v\geq \psi,\qquad v\not \equiv \psi \qquad\text{on }\partial A.
\end{equation}
If $x\in \partial  B_{\frac{\sigma-r}{2}}(z_0)$, then by \eqref{isolatedsingularlemma:eqnewcompsi:1},
\begin{equation}\label{isolatedsingularlemma:eqnewcompsi:2}
v(x)\geq m=\psi(x).
\end{equation}
If  $x\in\partial  B_\sigma(z_0)$ and  $d(x,\partial S_i)\geq r$, then 
   by \eqref{isolatedsingularlemma:eq6}, 
\begin{equation}\label{isolatedsingularlemma:eqnewcompsi:3}
v(x) \ge 0 > \psi(x).
\end{equation} 
We next consider the case $x \in \partial B_\sigma(z_0)$ with $d(x,\partial S_i)< r$.
For $r \in \left(0,\frac{\sigma}{2}\right)$, we have
\begin{equation}\label{isolatedsingularlemma:eq9}
\psi(x) = -\frac{m}{2^\gamma - 1} \frac{\sigma^\gamma - (\sigma - r)^\gamma}{\sigma^\gamma} 
\le -\frac{Cm}{\sigma} r,
\end{equation}
where $C$ depends only on $\gamma$.

Let $\theta_0<\pi$ be the angle of $S_j$ at $y_k$.
By the asymptotic-cone trapping at $y_k$, $S_j$
is locally contained in a cone with vertex at
$y_k$ and opening $\theta_0+\delta<\pi$.
The ball $B_{\sigma+R}(z_0)$ is tangent to $S_j$
at $y_k$. Since $x_0$ lies in the interior of the circular
arc, we may choose $\delta>0$ sufficiently small
so that $B_{\sigma+R}(z_0)$ is tangent to neither
of the two boundary rays  of the enlarged cone. The geometry of the cone then yields,
for $r>0$ sufficiently small,
\[
B_{\sigma+R+r}(z_0)\cap S_j
\subset B_{cr}(y_k)\cap S_j
\]
for some constant $c>0$ independent of $r$. Therefore, if  $x \in \partial B_\sigma(z_0)$ and $d(x, \partial S_i) < r$, then, recalling \eqref{isolatedsingularlemma:eq5}, we have
\begin{equation}\label{isolatedsingularlemma:eq10}
v(x) = -\overline{u}_j(x) \ge -\sup_{B_{\sigma + R + r}(z_0) \cap S_j} u_j
\ge -\sup_{B_{c r}(y_k) \cap S_j} u_j.
\end{equation}
 Let $\alpha = \alpha(\cdot, \lambda, \Lambda)$ be as in Theorem~\ref{Puccisolconesthm}. By parts (iii) and (iv) of the theorem, we have
\[
\beta_\delta := \alpha(\theta_0 + \delta, \lambda, \Lambda) > \alpha(\pi, \lambda, \Lambda) = 1.
\]
By Lemma~\ref{u_iksuperratcornerle}, for $r>0$ sufficiently small and
$x\in B_{cr}(y_k)\cap S_j$, 
\[
u_j(x)
\le C_\delta (cr)^{\beta_\delta-1}d(x,\partial S_j)
\le C_\delta (cr)^{\beta_\delta-1}|x-y_k|
\le C_\delta r^{\beta_\delta},
\]
where the constant $C_\delta$ has been enlarged if necessary.
Combining this estimate with \eqref{isolatedsingularlemma:eq9} and
\eqref{isolatedsingularlemma:eq10}, and using $\beta_\delta>1$, we obtain that, for
$x\in\partial B_\sigma(z_0)$ with $d(x,\partial S_i)<r$ and $r$ sufficiently small,
\[
v(x)
\geq
-C_\delta r^{\beta_\delta}
>
-\frac{Cm}{\sigma}\,r
\geq
\psi(x).
\]
Together with \eqref{isolatedsingularlemma:eqnewcompsi:2} and
\eqref{isolatedsingularlemma:eqnewcompsi:3}, this proves
\eqref{isolatedsingularlemma:eqnewcompsi}.
Since, by \eqref{isolatedsingularlemma:eq4}, 
\[
\sM^-v\leq0\leq\sM^-\psi
\qquad\text{in }A,
\]
the comparison principle yields $v\geq\psi$ in $A$.
By \eqref{isolatedsingularlemma:eq13}, $\psi$ touches $v$ from below at an interior
point of $A$. Hence, by the strong comparison principle,
$v\equiv\psi$ in $A$, contradicting
\eqref{isolatedsingularlemma:eqnewcompsi}. Therefore, increasing $\bar k$ if necessary,
we conclude that, for every $k\geq\bar k$, the points
$x_k^1$ and $x_k^2$ cannot belong to the boundary
of the same connected component of any $S_i$,
with $i\neq j$.

The conclusion of the lemma now follows by adapting
the argument in Lemma~8.9 of \cite{CL2}.
Since
$ 
|x_k^1-x_k^2|<R,
$ 
while the supports of two different populations are separated by at
least distance $R$, the points $x_k^1$ and $x_k^2$ must belong to the boundaries of  two
different connected components of the same population. 
By Lemma~\ref{finitecomlemma},  passing to a
subsequence and relabeling if necessary, we may assume
that, for every $k\geq\bar k$,
\[
x_k^1\in\partial S_i^1\setminus\partial S_i^2,
\qquad
x_k^2\in\partial S_i^2\setminus\partial S_i^1,
\]
where $S_i^1$ and $S_i^2$ are two fixed distinct
connected components of $S_i$, for some $i\neq j$.
As shown in the proof of Lemma~\ref{circulararclemma},
the distance-realizing segments associated with
distinct singular points cannot intersect in their
interiors, by the separation property.
Consider the singular points $y_k$ and $y_{k+1}$, and set
$$
K_k:=\overline{S_i^1}\cup\overline{S_j^1}
\cup[y_k,x_k^1]\cup[y_{k+1},x_{k+1}^1].
$$
By separation, $S_i^2$ avoids $K_k$. Since $S_i^2$ is connected,
it lies in a component $D_k$ of $\mathbb R^2\setminus K_k$. Moreover,
$
\partial D_k\subset
\partial S_i^1\cup\partial S_j^1
\cup[y_k,x_k^1]\cup[y_{k+1},x_{k+1}^1].
$
For the next singular point $y_{k+2}$, separation and
nonintersection imply that $(y_{k+2},x_{k+2}^2]$ avoids $K_k$.
Since $x_{k+2}^2\in\partial S_i^2\subset\overline{D_k}$ and
$x_{k+2}^2\notin K_k$, this segment lies in $D_k$, and
$y_{k+2}\in\partial D_k$. For $k$ large, $|x_{k+2}^1-x_{k+2}^2|<R$, so the angle between the
realizing segments at $y_{k+2}$ is less than $\pi/3$. Thus the
smaller circular sector, excluding its vertex and circular arc,
lies in
$
B_R(y_{k+2})\cap B_R(x_{k+2}^1)\cap B_R(x_{k+2}^2).
$
By separation, this sector avoids
$\overline{S_i^1}\cup\overline{S_j^1}$. Since the two older
segments in $K_k$ are compact and avoid $y_{k+2}$, a sufficiently
small portion of the sector also avoids them. This portion meets
$(y_{k+2},x_{k+2}^2]\subset D_k$, so it lies in $D_k$. The segment
$(y_{k+2},x_{k+2}^1)$ avoids $K_k$ and has points in this sector;
hence it too lies in $D_k$. The crosscut $[y_{k+2},x_{k+2}^1]$ separates $D_k$ into two
connected regions $D_k^1,D_k^2$, with $y_k$ and $y_{k+1}$ on
their respective boundaries. The segments $(y_k,x_k^2]$ and
$(y_{k+1},x_{k+1}^2]$ lie in $D_k$ and avoid the crosscut, so they
reach $\partial S_i^2$ in different regions. Since the regions are
open, both intersect $S_i^2$, contradicting its connectedness and
its disjointness from the crosscut. The proof is complete.
\end{proof}

 \subsection{Proof of Theorem~\ref{singularsetthm}}
\begin{proof}
By Lemma~\ref{isolatedsingularlemma}, the set of singular
points in $\Omega_R$ has no limit points in $\Omega$.
Since $\overline{\Omega_R}\Subset\Omega$, it follows that
the set of singular points in $\Omega_R$ is finite. As a consequence, its complement in the free boundary
in $\Omega_R$, that is, the set of regular points,
is relatively open. The $C^1$ regularity of the set of regular points follows
from Proposition~\ref{C1freeboundarylem}.
\end{proof}

 \section{Proof of Theorem~\ref{equalanglethm}}\label{equalanglethm:sec} 
In this section, we prove that, under the assumptions of Theorem~\ref{equalanglethm}, two free boundary points in $\Omega$ at distance $R$ have the same
asymptotic opening angle.
 \begin{proof}  By the assumptions in Theorem~\ref{equalanglethm},
we may consider two corresponding side-by-side
closed portions
\[
\Gamma_i\subset\partial S_i\cap\Omega,
\qquad
\Gamma_j\subset\partial S_j\cap\Omega,
\]
having $x_0$ and $y_0$, respectively, as endpoints.
All points of these portions other than $x_0$
and $y_0$, respectively, are regular. Moreover,
both portions are locally of class $C^{1,1}$,
with uniform $C^{1,1}$ bounds up to their
respective endpoints.

We first prove that
\begin{equation}\label{angleineqthem}
\theta_i\le\theta_j.
\end{equation}
The reverse inequality follows by interchanging the roles of $x_0$
and $y_0$.

If $\theta_i=0$, then \eqref{angleineqthem} is immediate. Thus, we may
assume that $\theta_i>0$.

Suppose, by contradiction, that $\theta_j<\theta_i$. Choose
$\delta>0$ sufficiently small so that
\[
\theta_j+\delta<\theta_i-\delta<\pi.
\]
Let $\alpha=\alpha(\cdot,\lambda,\Lambda)$ be as in
Theorem~\ref{Puccisolconesthm}, and set
\[
\alpha_\delta
:=
\alpha(\theta_i-\delta,\lambda,\Lambda),
\qquad
\beta_\delta
:=
\alpha(\theta_j+\delta,\lambda,\Lambda).
\]

Since $\alpha(\cdot,\lambda,\Lambda)$ is strictly decreasing and
$\alpha(\pi,\lambda,\Lambda)=1$, we have
\begin{equation*}\label{equalanglethm:exponents}
1<\alpha_\delta<\beta_\delta.
\end{equation*}

Let
\[
\{x_k\}\subset\Gamma_i,
\qquad
B_{s_k}(p_k)\subset S_i,
\qquad
x_k\in\partial B_{s_k}(p_k),
\qquad
|x_k-x_0|\leq Cs_k,
\]
with $s_k\to0$ as $k\to\infty$, be the sequence of regular points and corresponding interior tangent
balls provided by Lemma~\ref{u_iksuperatcornerle}. Then,
\begin{equation}\label{equalanglethm:lowergrowth}
u_i(x)
\ge
c_\delta s_k^{\alpha_\delta-1}
d\bigl(x,\partial B_{s_k}(p_k)\bigr)
\qquad
\text{for every }x\in B_{s_k}(p_k).
\end{equation}

Since $x_k$ is regular, there exists a unique point
$y_k\in\partial C_i$ such that
$ |x_k-y_k|=R$ (recall the definition of $C_i$ in \eqref{C_idef}).
By the choice of the side-by-side portions, we have
$
y_k\in\Gamma_j.
$
 Up to passing to a subsequence, we may assume that
$y_k\to\bar y\in\Gamma_j$.
We first assume that $\bar y=y_0$.
We will rule out the case $\bar y\neq y_0$
at the end of the proof.

By the uniform $C^{1,1}$ regularity of
$\Gamma_i$ up to $x_0$, its exterior unit normal
$\nu_i$ extends Lipschitz continuously to $x_0$.
Since
\[
y_k=x_k+R\nu_i(x_k),
\]
passing to the limit and recalling that $\bar y=y_0$,
we obtain
\[
y_0=x_0+R\nu_i(x_0),
\]
where $\nu_i(x_0)$ denotes the one-sided limiting
normal along $\Gamma_i$. Hence,
\[
\begin{aligned}
|y_k-y_0|
&\le |x_k-x_0|
 +R|\nu_i(x_k)-\nu_i(x_0)|\le (1+RL)|x_k-x_0|,
\end{aligned}
\]
where $L$ is the Lipschitz constant of $\nu_i$.
Recalling that $|x_k-x_0|\le Cs_k$, we conclude that
\begin{equation}\label{|y0-yk|equalanglethm}
|y_k-y_0|\le Cs_k,
\end{equation}
for some constant $C>0$ independent of $k$.

We next establish the separation properties needed below. 

Since $x_k$ is regular and $y_k\in\partial S_j$ is its unique
distance-realizing point, there exists $0<\rho_k<s_k$ such that 
\begin{equation}\label{equalanglthm:eq1}
\begin{aligned}
d(x_k,S_l)&\ge R+4\rho_k,
&& l\neq i,j,\\
d\bigl(x_k,\operatorname{supp}f_l\bigr)&\ge R+4\rho_k,
&& l\neq i.
\end{aligned}
\end{equation}
Indeed, if not, there would  exist  a second distance-realizing point for
$x_k$, contradicting its regularity. 
Define
\[
q_k
:=
x_k+\frac{\rho_k}{s_k}(p_k-x_k).
\]
Then
\[
B_{\rho_k}(q_k)\subset B_{s_k}(p_k)\subset S_i,
\qquad
x_k\in\partial B_{\rho_k}(q_k).
\]
For every $x\in B_{\rho_k}(q_k)$, using \eqref{equalanglthm:eq1}  and the fact that $|x-x_k|<2\rho_k$, we
obtain
\[
d(x,S_l)>R+\rho_k,
\qquad l\neq i,j,
\]
\[
d\bigl(x,\operatorname{supp}f_l\bigr)>R+\rho_k,
\qquad l\neq i.
\]
Since $x_0\in\Omega$, $q_k\to x_0$, and $\rho_k\to0$, for all sufficiently large $k$ we have
\[
d\bigl(B_{\rho_k}(q_k),\partial\Omega\bigr)>\rho_k.
\]
Consequently,
\begin{equation}\label{equalanglthm:eq2}
\begin{split}
&B_{\rho_k}(q_k)\subset
\Omega_{\rho_k}
:=
\{x\in\Omega:d(x,\partial\Omega)>\rho_k\},\\
&B_{\rho_k}(q_k)\subset
A^l_{R+\rho_k}
:=
\{x\in A^l:d(x,\partial A^l)>R+\rho_k\},
\qquad l\neq i,\\
&B_{\rho_k}(q_k)\subset
(S_l)_{R+\rho_k}
:=
\{x\in\Omega:d(x,S_l)>R+\rho_k\},
\qquad l\neq i,j,
\end{split}
\end{equation}
where the sets $A^l$ are defined in~\eqref{Aset}.

Fix
$
0<r<\rho_k/2,
$
and define, for $x\in \overline B_{\rho_k}(q_k)$,
\[
\underline u_i(x)
:=
\inf_{B_r(x)}u_i,
\qquad
\overline u_l(x)
:=
\sup_{B_{R+r}(x)}u_l,
\quad l\neq i.
\]
Arguing as in the proof of Theorem~\ref{sharpinterface:thm}, we obtain
\[
\sM^-\left(
\underline u_i-\sum_{l\neq i}\overline u_l
\right)
\le0
\qquad
\text{in }B_{\rho_k}(q_k).
\]
By \eqref{equalanglthm:eq2},
\[
\overline u_l=0
\qquad
\text{in }B_{\rho_k}(q_k),
\quad l\neq i,j.
\]
Therefore, the function
\[
v:=\underline u_i-\overline u_j
\]
satisfies
\begin{equation}\label{equalanglethm:viscosityineq}
\sM^-(v)\le0
\qquad
\text{in }B_{\rho_k}(q_k).
\end{equation}

The functions $\underline u_i$ and $\overline u_j$ have adjacent
supports in $B_{\rho_k}(q_k)$, with common boundary
\[
\Gamma
:=
\left\{
x\in B_{\rho_k}(q_k):
d(x,\partial S_i)=r
\right\}.
\]
Indeed, if
$
d(x,\partial S_i)>r,
$
then $B_r(x)\subset S_i$, while, by the separation property,
$B_{R+r}(x)$ does not intersect the support of $u_j$.  Therefore, 
\[
\underline u_i(x)>0,
\qquad
\overline u_j(x)=0.
\]
On the other hand, if
$
d(x,\partial S_i)<r,
$
then $B_r(x)$ reaches $\partial S_i$, and hence $\underline u_i(x)=0$. Moreover, by Theorem~\ref{sharpinterface:thm} and the separation in \eqref{equalanglthm:eq2}, the ball $B_{R+r}(x)$ intersects $S_j$. Therefore,
$$ 
\underline u_i(x)=0,
\qquad
\overline u_j(x)>0.
$$
Consequently, in $ B_{\rho_k}(q_k)$, 
\begin{equation}\label{equalanglethm:eq3_new}
v=
\begin{cases}
\underline u_i>0,
& d(x,\partial S_i)>r\\[1mm]
0,
& d(x,\partial S_i)=r\\[1mm]
-\overline u_j<0,
& d(x,\partial S_i)<r.
\end{cases}
\end{equation}

Set
\[
e_k:=\frac{q_k-x_k}{|q_k-x_k|}.
\]
Then the ball $B_{\rho_k-r}(q_k)$ is contained in the positivity set
of $v$ and is tangent to $\Gamma$ at
\begin{equation}\label{xk+ekpointdef}
x_k+re_k
\in
\partial B_{\rho_k-r}(q_k)\cap\Gamma.
\end{equation}

Since $ B_{\rho_k}(q_k)\subset B_{s_k}(p_k)$,  for every
$x\in B_{\rho_k}(q_k)$,
\[
d\bigl(x,\partial B_{s_k}(p_k)\bigr)
\ge
d\bigl(x,\partial B_{\rho_k}(q_k)\bigr).
\]
Hence, by \eqref{equalanglethm:lowergrowth},
\begin{equation}\label{equalanglethm:smallballgrowth}
u_i(x)
\ge
c_\delta s_k^{\alpha_\delta-1}
d\bigl(x,\partial B_{\rho_k}(q_k)\bigr)
\qquad
\text{in }B_{\rho_k}(q_k).
\end{equation}

Define
\[
m_k
:=
\inf_{B_{\frac{\rho_k+r}{2}}(q_k)}u_i
=
\inf_{B_{\frac{\rho_k-r}{2}}(q_k)}\underline u_i
=
\inf_{B_{\frac{\rho_k-r}{2}}(q_k)}v.
\]
By \eqref{equalanglethm:smallballgrowth}, since
\[
d\bigl(x,\partial B_{\rho_k}(q_k)\bigr)
\geq \frac{\rho_k-r}{2}
\qquad\text{for }x\in B_{\frac{\rho_k+r}{2}}(q_k),
\]
and $r<\rho_k/2$, we obtain
\begin{equation}\label{m_kestimate}
m_k
\ge
c_\delta
s_k^{\alpha_\delta-1}\frac{\rho_k-r}{2}
\ge
c_\delta
s_k^{\alpha_\delta-1}\rho_k,
\end{equation}
where $c_\delta$ has been decreased if necessary.

Let
\[
\psi(x)
:=
\frac{m_k}{2^\gamma-1}
\left(
\frac{(\rho_k-r)^\gamma}{|x-q_k|^\gamma}-1
\right),
\]
where
$
\gamma\geq 
\max\left\{1,\frac{\Lambda-\lambda}{\lambda}\right\}.
$
Then
\[
\begin{cases}
\sM^-\psi\ge0
&\text{in }\mathbb R^2\setminus\{q_k\}\\
\psi=0
&\text{on }\partial B_{\rho_k-r}(q_k)\\
\psi=m_k
&\text{on }\partial B_{\frac{\rho_k-r}{2}}(q_k),
\end{cases}
\]
see Lemma~\ref{fondamentalsollem}. By
\eqref{xk+ekpointdef},
\begin{equation}\label{equalanglethm:eq13}
v(x_k+re_k)=\psi(x_k+re_k)=0.
\end{equation}
Define
$$A:=B_{\rho_k}(q_k)
\setminus
\overline{B}_{\frac{\rho_k-r}{2}}(q_k).$$
We will show that, for $k$ sufficiently large, 
\begin{equation}\label{equalanglethm:eq1_new}v\geq \psi,\qquad v\not \equiv \psi \qquad\text{on }\partial A.
\end{equation}
If $x\in \partial  B_{\frac{\rho_k-r}{2}}(q_k)$, then 
\begin{equation}\label{equalanglethm:eq2_new}
v(x)\geq m_k=\psi(x).
\end{equation}
If  $x\in\partial B_{\rho_k}(q_k)$ and  $d(x,\partial S_i)\geq r$, then 
   by \eqref{equalanglethm:eq3_new}, 
\begin{equation}\label{equalanglethm:eq13_new}
v(x) \ge 0 > \psi(x).
\end{equation}

We next consider the case $x\in\partial B_{\rho_k}(q_k)$ with
$d(x,\partial S_i)<r$. By
\eqref{m_kestimate} we have
\begin{equation}\label{equalanglethm:eq9}
\psi(x)
=
-\frac{m_k}{2^\gamma-1}
\frac{\rho_k^\gamma-(\rho_k-r)^\gamma}{\rho_k^\gamma}
\leq
-\frac{Cm_k}{\rho_k}\,r
\leq
-c_\delta s_k^{\alpha_\delta-1}r,
\end{equation}
where $c_\delta>0$ has been decreased if necessary.

On the other hand, by \eqref{equalanglethm:eq3_new}
\begin{equation}\label{equalanglethm:eq10}
v(x)
=
-\overline u_j(x)
\ge
-\sup_{B_{\rho_k+R+r}(q_k)\cap S_j}u_j.
\end{equation}

Since
$
B_{\rho_k+R}(q_k)\cap S_j=\emptyset,
$
every point
$
z\in B_{\rho_k+R+r}(q_k)\cap S_j
$
satisfies
$
d(z,\partial S_j)\le r.
$
Moreover, by the uniqueness of the distance-realizing point $y_k$,
after decreasing $\rho_k$ if necessary, and using
\eqref{|y0-yk|equalanglethm}, we obtain
\[
B_{\rho_k+R+r}(q_k)\cap S_j
\subset B_{Cs_k}(y_0)
\]
for every $0<r<\rho_k/2$, where $C>0$ is independent of $k$ and $r$.  Applying Lemma~\ref{u_iksuperratcornerle} at $y_0$, and absorbing the
constant $C$ into $C_\delta$, we obtain
\[
u_j(z)
\le
C_\delta
s_k^{\beta_\delta-1}
d(z,\partial S_j)
\le
C_\delta
s_k^{\beta_\delta-1}r
\]
for every
$
z\in B_{\rho_k+R+r}(q_k)\cap S_j.
$
Therefore, by \eqref{equalanglethm:eq10},  if
$x\in\partial B_{\rho_k}(q_k)$ and
$d(x,\partial S_i)<r$, then
\[
v(x)
\ge
-C_\delta s_k^{\beta_\delta-1}r.
\]
Since
$
1<\alpha_\delta<\beta_\delta,
$ and $s_k\to0$, 
for all sufficiently large $k$ we have 
\[
-c_\delta s_k^{\alpha_\delta-1}r
<
-C_\delta s_k^{\beta_\delta-1}r.
\]
Combining this with \eqref{equalanglethm:eq9}, we obtain $\psi(x)< v(x)$
for all $x\in\partial B_{\rho_k}(q_k)$ with 
$d(x,\partial S_i)<r$. 
Together with  \eqref{equalanglethm:eq2_new} and \eqref{equalanglethm:eq13_new}, this yields  \eqref{equalanglethm:eq1_new}. Since
\[
\sM^-v\le0\le\sM^-\psi\qquad\text{in }A,
\]
the comparison principle yields $v\geq\psi$ in $A$.
By \eqref{equalanglethm:eq13}, $\psi$ touches $v$ from below at an interior
point of $A$. Hence, by the strong comparison principle,
$v\equiv\psi$ in $A$, contradicting
\eqref{equalanglethm:eq1_new}.

Therefore, in the case $\bar y=y_0$, we obtain $\theta_i\le\theta_j.$

It remains to rule out the case $\bar y\neq y_0$.
Since $\bar y\in\Gamma_j\setminus\{y_0\}$,
$\bar y$ is regular and has opening angle $\pi$.
Moreover, $x_0$ is its unique distance-realizing 
point, and $x_0=\bar y+R\nu_j(\bar y)$.
Since $\Gamma_j$ is of class $C^{1,1}$ near
$\bar y$, we may interchange the roles of the two
populations and repeat the above comparison
argument at $\bar y$ and $x_0$, obtaining $\pi\leq\theta_i.$
Consequently, $\theta_i=\pi$, so that $x_0$
is regular. This contradicts the fact that
$x_0$ realizes the distance $R$ at two distinct
points, $y_0$ and $\bar y$.
Therefore, $\bar y=y_0$.

Interchanging the roles of $x_0$ and $y_0$
and repeating the argument yields the reverse
inequality. Hence $\theta_i=\theta_j$.
\end{proof}

\section{Estimates uniform in $R$}\label{Uniformestsec}
In this section, we prove the uniform Lipschitz estimate
stated in Theorem~\ref{Uniform_Lip_Thm} and deduce Corollary~\ref{convertoadjacent:cor}.
\begin{lemma}\label{Uniform_Lipschitz_lemma}
There exists a constant $C>0$, independent of $R$, such that for every open set $\widetilde\Omega\Subset\Omega$, every
$
x_0\in \partial S_i\cap\widetilde\Omega,
$
 and every
$
0<r<d(\widetilde\Omega,\partial\Omega)/4,
$
we have
\begin{equation}\label{Uniform_Lipschitz_lemma:maineq}
\sup_{B_r(x_0)}u_i^R
\leq
\frac{C}{d(\widetilde\Omega,\partial\Omega)}\,r,
\qquad i=1,\ldots,K.
\end{equation}
\end{lemma}
\begin{proof}
For $n=1$, the conclusion follows directly from the convexity and uniform boundedness of the limiting functions. We therefore assume $n\geq2$.

Set
$$
d_{\widetilde\Omega}:=\frac{d(\widetilde\Omega,\partial\Omega)}{4}.
$$
Fix $0<r<d_{\widetilde\Omega}$ and suppose that, for some $M>0$, there exist an index $i\in\{1,\ldots,K\}$ and a point
$
x_0\in\partial S_i\cap\widetilde\Omega
$
such that
\begin{equation}\label{Lipschitzregularity:eq0}
\sup_{B_r(x_0)}u_i^R\ge Mr.
\end{equation}
We will show that this leads to a contradiction if $M$ is sufficiently large.

For simplicity of notation, in what follows we write $u:=u_i^R$. 

Let
$
y_0\in \overline{B_r(x_0)}\cap S_i
$
be such that
$
u(y_0)\geq Mr.
$
Set
$
h:=d(y_0,\partial S_i)>0.
$
Then
$
B_h(y_0)\subset S_i
$
and, since $x_0\in\partial S_i$,
$
h\le |x_0-y_0|\le r.
$
Therefore,
$$
\mathcal M^-(u)=0
\qquad\text{in }B_h(y_0).
$$
By Harnack's inequality, there exists a constant $c=c(n,\lambda,\Lambda)>0$ such that
$$
u(x)\ge c\,u(y_0)\geq cMr\ge cMh,
\qquad x\in B_{\frac h2}(y_0).
$$
Consequently, by Lemma~\ref{susolution-tangentballlem}, there exists a universal constant $C_1>0$ such that
\begin{equation}\label{Lipschitzregularity:eq1}
u(x)\ge C_1M\,d(x,\partial B_h(y_0)),
\qquad
x\in B_h(y_0)\setminus B_{\frac h2}(y_0).
\end{equation}
Since $x_0\in\widetilde\Omega$, $|y_0-x_0|\le r$, and $h\le r<d_{\widetilde\Omega}$, we have
$$
d(y_0,\partial\Omega)
\ge d(\widetilde\Omega,\partial\Omega)-r
>3d_{\widetilde\Omega}.
$$
Hence
$
B_{2h}(y_0)\subset\Omega
$
and
$
d(B_{2h}(y_0),\partial\Omega)>d_{\widetilde\Omega}.
$

If $R\ge d_{\widetilde\Omega}$, then Theorem~\ref{main theorem3-old}-(1), applied in a slightly larger open set $\widetilde\Omega'\Subset\Omega$ such that
$
B_r(x_0)\subset\widetilde\Omega'
$ and $d(\widetilde\Omega',\partial\Omega)\geq 2d_{\widetilde\Omega}$,
gives
$$
[u]_{C^{0,1}(\widetilde\Omega')}
\le \frac{C}{d_{\widetilde\Omega}}.
$$
Hence, \eqref{Uniform_Lipschitz_lemma:maineq} follows.
We may therefore assume that
$
R<d_{\widetilde\Omega}.
$
In particular,
$
d(B_{2h}(y_0),\partial\Omega)>R.
$

For $\rho>0$ sufficiently small and $x\in \overline B_{2h}(y_0)$, define
$$
\underline u_{i,\rho}(x):=\inf_{B_\rho(x)}u,
\qquad
\overline u_{j,R+\rho}(x):=
\sup_{B_{R+\rho}(x)}u_j^R,
\qquad j\neq i,
$$
where we make explicit the dependence on $\rho$ and $R$.

Arguing as in the proof of Theorem~\ref{sharpinterface:thm} and then letting $\rho\to0^+$, we obtain
\begin{equation}\label{Lipschitzregularity:eq2}
\mathcal M^-(u-v)\le0
\qquad\text{in }B_{2h}(y_0),
\end{equation}
in the viscosity sense, where
$$
v:=\sum_{j\neq i}\overline u_{j,R}.
$$
Notice that, by the separation property of the supports, $uv=0$ in $\Omega$.

Let
$$
z_0\in\partial B_h(y_0)\cap\partial S_i
$$
be such that
$
|z_0-y_0|=d(y_0,\partial S_i)=h.
$
Since $x_0\in\widetilde\Omega$,
$$
d(x_0,\partial\Omega)\ge d(\widetilde\Omega,\partial\Omega)
=4d_{\widetilde\Omega}.
$$
Moreover,
$$
|z_0-x_0|
\le |z_0-y_0|+|y_0-x_0|
\le h+r
\le 2r
<2d_{\widetilde\Omega}.
$$
Hence $
d(z_0,\partial\Omega)>2d_{\widetilde\Omega},
$
and therefore
$$
d\big(B_{d_{\widetilde\Omega}}(z_0),\partial\Omega\big)
>d_{\widetilde\Omega}>R.
$$
By Lemma~\ref{suponballs-lemma}, for every $j\neq i$,
$$
\mathcal M^-(\overline u_{j,R})\ge0
\qquad\text{in }B_{d_{\widetilde\Omega}}(z_0)
$$
in the viscosity sense. Consequently,
$$
\lambda\Delta v
\ge \mathcal M^-(v)
\ge \sum_{j\neq i}\mathcal M^-(\overline u_{j,R})
\ge0
\qquad\text{in }B_{d_{\widetilde\Omega}}(z_0),
$$
in the viscosity sense (see Appendix~\ref{appendix:pucci}). Hence
$$
\Delta v\ge0
\qquad\text{in }B_{d_{\widetilde\Omega}}(z_0).
$$
Similarly, since $d(B_{2h}(y_0),\partial\Omega)>R$, we  have
$$
\Delta v\ge0
\qquad\text{in }B_{2h}(y_0).
$$
Moreover, since $\mathcal M^-(u)\geq0$ in $\Omega$,
$$
\Delta u\ge0
\qquad\text{in }B_{d_{\widetilde\Omega}}(z_0).
$$
Finally, by the maximum principle,
$$
0\le u_j^R\le
\sup_{\partial\Omega}f_j,
\qquad j=1,\ldots,K.
$$
Thus, by assumption~\eqref{uniforminR_bound_f_i}, there exists a constant $N_0>0$, independent of $R$, such that
\begin{equation}\label{uniformLinfbound_i_bis}
0\le u,\,v\le N_0.
\end{equation}
We next prove that there exist a constant $C_2>0$, depending only on $n,\lambda,\Lambda$ and $N_0$, and a radius
$
0<\bar\rho< h/4
$
such that
\begin{equation}\label{Lipschitzregularity:eq3}
v(x)\le
\frac{C_2}{M d_{\widetilde\Omega}^2}\,
d(x,\partial B_h(y_0)),
\qquad
x\in B_{4\bar\rho}(z_0).
\end{equation}

To prove \eqref{Lipschitzregularity:eq3}, we distinguish two cases.

\medskip

{\em Case 1: There exists a sequence of radii $\{\rho_k\}$ such that $\rho_k\to0$ as $k\to\infty$ and
$$
|\{v>0\}\cap B_{\rho_k}(z_0)|
<
\delta\,|B_{\rho_k}(z_0)|,
$$
where $\delta>0$ will be chosen later.}

Passing to a subsequence, we may assume that
$$
\rho_{k+1}
<
\frac{\rho_k}{16},
\qquad k\ge1,\qquad \rho_1<h.
$$
 
 By \eqref{uniformLinfbound_i_bis},
$$ \sup_{B_{\rho_1}(z_0)}v\le N_1\rho_1,
\qquad
N_1:=\frac{N_0}{\rho_1}.
$$
Since
$$
|\{v>0\}\cap B_{\rho_1}(z_0)|
<
\delta |B_{\rho_1}(z_0)|,
$$
Lemma~\ref{Linfinitydecayharmonic} gives
$$
\sup_{B_{\frac{\rho_1}{2}}(z_0)}v
\le
\delta 2^n N_1\rho_1.
$$
Since $B_h(y_0)\subset S_i$ and $u$ and $v$ have disjoint supports in $\Omega$,  it follows that $v=0$ in $B_h(y_0)$. Applying Proposition~\ref{wallbarriersprop}, there exists a universal constant $C>1$ such that  
$$
v(x)\le
C\delta 2^n N_1\,d(x,\partial B_h(y_0))
$$
for all
$
x\in B_{\frac{\rho_1}{4}}(z_0)\setminus B_h(y_0)
$
such that
$
d(x,\partial B_h(y_0))<\frac{\rho_1}{16}.
$
Choose
\begin{equation}\label{choiceofdelta:uniflipthm}
\delta:=\frac{1}{2^{n+1}C}.
\end{equation}
Since $v=0$ in $B_h(y_0)$, it follows that
\begin{equation}\label{Lipschitzregularity:eq3bis}
v(x)\le
\frac{N_1}{2}\,
d(x,\partial B_h(y_0)),
\qquad
x\in B_{\frac{\rho_1}{16}}(z_0).
\end{equation}

If
$$
\frac{N_1}{2}
\le
\frac{1}{M d_{\widetilde\Omega}^2},
$$
then \eqref{Lipschitzregularity:eq3} with $C_2=1$ follows by taking
$
\bar\rho:=\rho_1/64.
$
Otherwise, consider the next radius $\rho_2<\rho_1/16$. By \eqref{Lipschitzregularity:eq3bis},
$$
\sup_{B_{\rho_2}(z_0)}v
\le
\frac{N_1}{2}\rho_2.
$$
Since
$$
|\{v>0\}\cap B_{\rho_2}(z_0)|
<
\delta |B_{\rho_2}(z_0)|,
$$
the same argument yields
$$
v(x)\le
\frac{N_1}{4}\,
d(x,\partial B_h(y_0)),
\qquad
x\in B_{\frac{\rho_2}{16}}(z_0).
$$
Iterating this construction, we obtain
$$
v(x)\le
\frac{N_1}{2^k}\,
d(x,\partial B_h(y_0)),
\qquad
x\in B_{\frac{\rho_k}{16}}(z_0).
$$
Choose $k$ sufficiently large that
$$
\frac{N_1}{2^k}
\le
\frac{1}{M d_{\widetilde\Omega}^2}.
$$
Then, with
$
\bar\rho:=\rho_k/64,
$
we obtain \eqref{Lipschitzregularity:eq3} with $C_2=1$.

\medskip

{\em Case 2: There exists $0<\rho_0<h/2$ such that, for every $0<\rho\le \rho_0$,
$$
|\{v>0\}\cap B_\rho(z_0)|
\ge
\delta\,|B_\rho(z_0)|,
$$
where $\delta$ is defined in \eqref{choiceofdelta:uniflipthm}.}

For every $0<\rho\le\rho_0$, since $uv=0$ in $B_\rho(z_0)$,
$$
|\{u=0\}\cap B_\rho(z_0)|
\geq 
|\{v>0 \}\cap B_\rho(z_0)|
\ge
\delta\,|B_\rho(z_0)|.
$$
Moreover, since $B_h(y_0)\subset S_i$ is tangent to $\partial S_i$ at $z_0$,
$$
|\{v=0\}\cap B_\rho(z_0)|
\geq 
|\{u>0 \}\cap B_\rho(z_0)|
\ge
|B_h(y_0)\cap B_\rho(z_0)|
\ge
c_n\,|B_\rho(z_0)|.
$$
Thus, we may apply the Poincar\'e--Sobolev inequality (see, for instance, \cite[Lemma 4.8]{han_elliptic_2011}) to obtain
$$
\int_{B_\rho(z_0)}u^2(y)\,dy
\le
C(n,\delta)\rho^2
\int_{B_\rho(z_0)}|\nabla u(y)|^2\,dy,
$$
and
$$
\int_{B_\rho(z_0)}v^2(y)\,dy
\le
C(n)\rho^2
\int_{B_\rho(z_0)}|\nabla v(y)|^2\,dy.
$$
Since
$
|y-z_0|^{n-2}\le \rho^{\,n-2}$ for 
$y\in B_\rho(z_0),
$
it follows that
$$
\int_{B_\rho(z_0)}u^2(y)\,dy
\le
C(n,\delta)\rho^n
\int_{B_\rho(z_0)}
\frac{|\nabla u(y)|^2}{|y-z_0|^{n-2}}\,dy,
$$
and
$$
\int_{B_\rho(z_0)}v^2(y)\,dy
\le
C(n)\rho^n
\int_{B_\rho(z_0)}
\frac{|\nabla v(y)|^2}{|y-z_0|^{n-2}}\,dy.
$$

We now apply the monotonicity formula, Theorem~\ref{mootonicitythm}, rescaled to the ball
$
B_{d_{\widetilde\Omega}}(z_0)\subset\Omega,
$
where both $u$ and $v$ are subharmonic. Set
\begin{equation}\label{N_2defLiplemm}
N_2:=\frac{N_0}{d_{\widetilde\Omega}}.
\end{equation}
Then
$$
0\le u,v\le N_0=N_2d_{\widetilde\Omega}
\qquad\text{in }B_{d_{\widetilde\Omega}}(z_0).
$$
Hence, for every $0<\rho<\rho_0<h/2$,
\begin{align*}
\int_{B_\rho(z_0)}u^2(y)\,dy
\int_{B_\rho(z_0)}v^2(y)\,dy
&\le
C(n,\delta)\rho^{2n+4}J_\rho(u,v)
\\
&\le
\frac{C(n,\delta)}{d_{\widetilde\Omega}^{2n+4}}
\rho^{2n+4}
\|u\|_{L^2(B_{d_{\widetilde\Omega}}(z_0))}^2
\|v\|_{L^2(B_{d_{\widetilde\Omega}}(z_0))}^2
\\
&\le
C(n,\delta)\rho^{2n+4}N_2^4.
\end{align*}

We next obtain a lower bound for
$
\int_{B_\rho(z_0)}u^2(y)\,dy.
$
By \eqref{Lipschitzregularity:eq1}, we have
\begin{align*}
\int_{B_\rho(z_0)}u^2(y)\,dy
&\ge
C_1^2M^2
\int_{B_h(y_0)\cap B_\rho(z_0)}
\big(h-|y-y_0|\big)^2\,dy
\\
&\ge
C_1^2M^2
\int_{B_{h-\frac{\rho}{2}}(y_0)\cap B_\rho(z_0)}
\big(h-|y-y_0|\big)^2\,dy
\\
&\ge
CM^2\rho^{n+2}.
\end{align*}
Indeed,
$
h-|y-y_0|\ge \frac{\rho}{2}
$
in $B_{h-\frac{\rho}{2}}(y_0)$, while
$
\left|
B_{h-\frac{\rho}{2}}(y_0)\cap B_\rho(z_0)
\right|
\ge c_n\rho^n.
$
Moreover, since $\rho<h/2$, the set
$
B_{h}(y_0)\cap B_\rho(z_0)
$
is contained in
$
B_h(y_0)\setminus B_{\frac h2}(y_0),
$
so that \eqref{Lipschitzregularity:eq1} applies.

Combining the previous two estimates, we obtain
$$
\int_{B_\rho(z_0)}v^2(y)\,dy
\le
\frac{C(n,\delta)N_2^4}{M^2}\rho^{n+2}.
$$
Let $x\in B_{\frac{\rho}{2}}(z_0)$. Then
$
B_{\frac{\rho}{2}}(x)\subset B_\rho(z_0).
$
Since $v\ge0$ is subharmonic, $v^2$ is also subharmonic. Hence,
\begin{align*}
v^2(x)
&\le
\frac{1}{|B_{\frac{\rho}{2}}(x)|}
\int_{B_{\frac{\rho}{2}}(x)}v^2(y)\,dy
\le
\frac{1}{|B_{\frac{\rho}{2}}(x)|}
\int_{B_\rho(z_0)}v^2(y)\,dy
\le
\frac{C(n,\delta)N_2^4}{M^2}\rho^2.
\end{align*}
Therefore,
$$
\sup_{B_{\frac{\rho}{2}}(z_0)}v
\le
\frac{C(n,\delta)N_2^2}{M}\rho.
$$

Since $B_h(y_0)\subset\{v=0\}$ and is tangent at $z_0$, Proposition~\ref{wallbarriersprop} yields
$$
v(x)
\le
\frac{C(n,\delta)N_2^2}{M}
\,d(x,\partial B_h(y_0))\qquad x\in B_{\frac{\rho}{16}}(z_0).
$$
Taking, for instance, $\rho=\rho_0/2$ and
$
\bar\rho:=\rho_0/128,
$
and recalling \eqref{N_2defLiplemm}, 
we obtain
$$
v(x)
\le
\frac{C(n,\delta)N_0^2}{M d_{\widetilde\Omega}^2}
\,d(x,\partial B_h(y_0)),
\qquad
x\in B_{4\bar\rho}(z_0).
$$
Since $\delta$ in \eqref{choiceofdelta:uniflipthm} depends only on $n,\lambda,\Lambda$, estimate~\eqref{Lipschitzregularity:eq3} follows with $C_2=C(n,\lambda,\Lambda)N^2_0$.
\medskip

Combining the two cases, we conclude that
\eqref{Lipschitzregularity:eq3} holds with
\[
C_2:=\max\{1,C(n,\lambda,\Lambda)N_0^2\}.
\]

We are now ready to obtain the final contradiction. Let $\bar\rho$ be as in \eqref{Lipschitzregularity:eq3}, and set
$$
y_1:=z_0+\frac{\bar\rho}{h}(y_0-z_0).
$$
Then
$
B_{\bar\rho}(y_1)\subset B_h(y_0)
$
is tangent to $\partial S_i$ at $z_0$, and
$
B_{2\bar\rho}(y_1)\subset B_{4\bar\rho}(z_0).
$

Let
$$
\psi(x)
=
\frac{C_1M}{2^\gamma-1}\frac{\bar\rho}{2}
\left(
\frac{\bar\rho^\gamma}{|x-y_1|^\gamma}-1
\right),
$$
where
$
\gamma\geq 
\max\left\{1,\frac{\Lambda(n-1)-\lambda}{\lambda}\right\}
$
and $C_1$ is as in \eqref{Lipschitzregularity:eq1}. By Lemma~\ref{fondamentalsollem},
$$
\begin{cases}
\mathcal M^-\psi\ge0
&\text{in }\mathbb R^n\setminus\{y_1\}\\[2mm]
\psi=C_1M\frac{\bar\rho}{2}
&\text{on }\partial B_{\frac{\bar\rho}{2}}(y_1)\\[2mm]
\psi=0
&\text{on }\partial B_{\bar\rho}(y_1)\\[2mm]
\psi=-\dfrac{C_1M\bar\rho}{2^{\gamma+1}}
&\text{on }\partial B_{2\bar\rho}(y_1).
\end{cases}
$$
Denote
$$
A:=B_{2\bar\rho}(y_1)\setminus
\overline{B}_{\frac{\bar\rho}{2}}(y_1).
$$
Since
$$
d\left(x,\partial B_h(y_0)\right)\ge \frac{\bar\rho}{2}
\qquad
\text{for }x\in\partial B_{\frac{\bar\rho}{2}}(y_1),
$$
and $v=0$ on $\partial B_{\frac{\bar\rho}{2}}(y_1)$, estimate \eqref{Lipschitzregularity:eq1} gives
$$
\psi=C_1M\frac{\bar\rho}{2}
\le u=u-v
\qquad
\text{on }\partial B_{\frac{\bar\rho}{2}}(y_1).
$$

On the outer boundary, first let
$
x\in\partial B_{2\bar\rho}(y_1)\cap\overline S_i.
$
Since $v=0$ in $\overline S_i$ and $\psi<0$ on $\partial B_{2\bar\rho}(y_1)$,
$$
\psi(x)<u(x)=u(x)-v(x).
$$

Next, let
$
x\in\partial B_{2\bar\rho}(y_1)\setminus\overline S_i.
$
Since $B_h(y_0)\subset S_i$, we have $x\notin B_h(y_0)$. Moreover, since
$
B_{\bar\rho}(y_1)\subset B_h(y_0)
$
and the two balls are tangent at $z_0$,
$$
d(x,\partial B_h(y_0))
\le
d(x,\partial B_{\bar\rho}(y_1))
=
\bar\rho.
$$
Therefore,
$$
\psi(x)
=
-\frac{C_1M\bar\rho}{2^{\gamma+1}}
\le
-\frac{C_1M}{2^{\gamma+1}}
d(x,\partial B_h(y_0)).
$$
Hence, by \eqref{Lipschitzregularity:eq3},
$$
\psi(x)
\le
-\frac{C_1M}{2^{\gamma+1}}
d(x,\partial B_h(y_0))
<
-\frac{C_2}{M d_{\widetilde\Omega}^2}
d(x,\partial B_h(y_0))
\le
-v(x)
\le
u(x)-v(x),
$$
provided
$$
M>
\left(
\frac{2^{\gamma+1}C_2}{C_1}
\right)^\frac{1}{2}
\frac{1}{d_{\widetilde\Omega}}.
$$
Thus,
$$
\psi\le u-v
\qquad\text{on }\partial A,
$$
and the inequality is strict on $\partial B_{2\bar\rho}(y_1)$.

Since
$
B_{2\bar\rho}(y_1)\subset B_{4\bar\rho}(z_0)\subset  B_{2h}(y_0),
$
by \eqref{Lipschitzregularity:eq2},
$$
\mathcal M^-(u-v)\le0
\qquad\text{in }A.
$$ 
By the comparison principle, $\psi\leq u-v$ in $A$. Since
$$
\psi(z_0)=(u-v)(z_0)=0,
\qquad
z_0\in A,
$$
the strong comparison principle implies
$$
\psi\equiv u-v
\qquad\text{in }A,
$$
contradicting the strict inequality on $\partial B_{2\bar\rho}(y_1)$.
Therefore, going back to \eqref{Lipschitzregularity:eq0},
we conclude that
$$
\sup_{B_r(x_0)}u_i^R
\le
\frac{C}{d_{\widetilde\Omega}}\,r,
$$
where $C$ is independent of $R$. This completes the proof.
\end{proof}

\subsection{Proof of Theorem~\ref{Uniform_Lip_Thm}.}

\begin{proof}
Theorem~\ref{Uniform_Lip_Thm} follows from Lemma~\ref{Uniform_Lipschitz_lemma} and the interior regularity theory. We provide the details for completeness.

By the maximum principle,
$$
0\le u_i^R\le
\sup_{\partial\Omega}f_i,
\qquad i=1,\ldots,K.
$$
Hence, by assumption~\eqref{uniforminR_bound_f_i}, there exists a constant $N_0>0$, independent of $R$, such that
\begin{equation}\label{N_0bound_lipthm}
0\le u_i^R\le N_0
\qquad\text{in }\Omega.
\end{equation}
 Let
 $$d_{\widetilde\Omega}:=\frac{d(\widetilde\Omega,\partial\Omega)}{4}.$$
 We first prove a uniform gradient bound in $S_i\cap\widetilde\Omega'$, where
$$\widetilde\Omega':=\left\{x\in\Omega\,:\,d(x,\partial\Omega)>2 d_{\widetilde\Omega}\right\}.$$
Let 
$x\in S_i\cap\widetilde\Omega'
$
and set
$
d_x:=d(x,\partial S_i).
$

If
$
d_x<d_{\widetilde\Omega}/8,
$
choose $x'\in\partial S_i$ such that
$
|x-x'|=d_x.
$
Then, $d(x',\partial\Omega)>d_{\widetilde\Omega}$ and 
$
B_{d_x}(x)\subset B_{2d_x}(x').
$
Therefore, by Lemma~\ref{Uniform_Lipschitz_lemma}, applied 
in the set 
$$\left\{x\in\Omega\,:\,d(x,\partial\Omega)> d_{\widetilde\Omega}\right\}$$
with $r=2d_x<d_{\widetilde\Omega}/4,$
we obtain
$$ 
\|u_i^R\|_{L^\infty(B_{d_x}(x))}
\le
\sup_{B_{2d_x}(x')}u_i^R
\le
\frac{C}{d_{\widetilde\Omega}}\,d_x.
$$
Since $B_{d_x}(x)\subset S_i$,
$$
\mathcal M^-(u_i^R)=0
\qquad\text{in }B_{d_x}(x),
$$
and the interior gradient estimate (see Theorem \ref{C2alphaRegularity}) gives
$$
|\nabla u_i^R(x)|
\le
\frac{C}{d_x}
\|u_i^R\|_{L^\infty(B_{d_x}(x))}
\le
\frac{C}{d_{\widetilde\Omega}}.
$$

If instead
$
d_x\ge d_{\widetilde\Omega}/8,
$
the interior gradient estimate and the bound \eqref{N_0bound_lipthm} yield
$$
|\nabla u_i^R(x)|
\le
\frac{CN_0}{d_{\widetilde\Omega}}.
$$
Thus,
\begin{equation}\label{uniform-gradient-thm-proofest}
|\nabla u_i^R(x)|
\le
\frac{C}{d_{\widetilde\Omega}},
\qquad
x\in S_i\cap\widetilde\Omega',
\end{equation}
where $C$ is independent of $R$.

Let now $x,y\in\widetilde\Omega$, and set 
$$
d_x:=d(x,S_i^c),\qquad d_y:=d(y,S_i^c).
$$
Without loss of generality, we may assume $d_y\leq d_x.$

If $|x-y|\geq2d_{\widetilde{\Omega}}$, by \eqref{N_0bound_lipthm},
$$|u_i^R(x)-u_i^R(y)|
\le 2N_0\leq \frac{N_0}{d_{\widetilde{\Omega}}}|x-y|.$$
Assume $|x-y|<2d_{\widetilde{\Omega}}$.

If
$
x,y\in\Omega\setminus S_i,
$
then
$$
u_i^R(x)=u_i^R(y)=0.
$$
Suppose that  $x\in S_i$. Then $d_x>0$. 

If
$
|x-y|<d_x,
$
then $y\in B_{d_x}(x)\subset S_i$. Therefore, the segment joining $x$ and $y$ is contained in $S_i$. Moreover, since $d(x,\partial\Omega)\geq 4d_{\widetilde{\Omega}}$ and $ |x-y|<2d_{\widetilde{\Omega}}$, the segment is contained in $\widetilde{\Omega}'$. 
Hence, by \eqref{uniform-gradient-thm-proofest},
$$
|u_i^R(x)-u_i^R(y)|
\le
\frac{C}{d_{\widetilde\Omega}}|x-y|.
$$
If instead
$
|x-y|\ge d_x,
$
choose $x'\in\partial S_i$ such that
$
|x-x'|=d_x.
$
Since $d_x\le |x-y|<2d_{\widetilde\Omega}$, we have
$
B_{d_x}(x)\subset S_i\cap\widetilde\Omega'.
$
Hence, by \eqref{uniform-gradient-thm-proofest},
$$
u_i^R(x)=|u_i^R(x)-u_i^R(x')|
\le
\frac{C}{d_{\widetilde\Omega}}d_x
\le
\frac{C}{d_{\widetilde\Omega}}|x-y|.
$$

If $y\notin S_i$, then $u_i^R(y)=0$, and therefore
$$
|u_i^R(x)-u_i^R(y)|
\le
\frac{C}{d_{\widetilde\Omega}}|x-y|.
$$

If instead $y\in S_i$,
choose $y'\in\partial S_i$ such that
$
|y-y'|=d_y.
$
Since
$
d_y\le d_x\le |x-y|,
$ as above,
$
B_{d_y}(y)\subset S_i\cap\widetilde\Omega',
$
and therefore
$$
u_i^R(y)=|u_i^R(y)-u_i^R(y')|
\le
\frac{C}{d_{\widetilde\Omega}}d_y
\le
\frac{C}{d_{\widetilde\Omega}}|x-y|.
$$
Thus,
$$
|u_i^R(x)-u_i^R(y)|
\le
\frac{C}{d_{\widetilde\Omega}}|x-y|.
$$

We conclude that
$$
[u_i^R]_{C^{0,1}(\widetilde\Omega)}
\le
\frac{C}{d_{\widetilde\Omega}},
$$
with $C$ independent of $R$. Together with the uniform $L^\infty$ bound in \eqref{N_0bound_lipthm}, this proves
the desired estimate. 
\end{proof}

\subsection{Proof of Corollary~\ref{convertoadjacent:cor}}
\begin{proof}
By Theorem~\ref{Uniform_Lip_Thm}, there exist a sequence $R_k\to0^+$ and functions $u_1,\ldots,u_K$ such that, for every $i=1,\ldots,K$,
$ u_i^{R_k}\to u_i$ locally uniformly in $\Omega$.
 The uniform Lipschitz estimates also imply that each $u_i$ is locally Lipschitz continuous in $\Omega$.

By the separation property of the functions $u_i^{R_k}$,
\[
u_i^{R_k}u_j^{R_k}=0,
\qquad i\ne j,
\]
and therefore
\[
u_iu_j=0
\qquad\text{in }\Omega.
\]
Moreover, stability of viscosity solutions gives
\[
\mathcal M^-(u_i)=0
\qquad\text{in }\{u_i>0\}.
\]
Arguing as in the proof of Theorem~\ref{sharpinterface:thm}, we obtain 
\begin{equation*}
    \mathcal M^-\left(
u_i^{R_k}-\sum_{j\ne i}\overline u^{R_k}_{j,R_k}
\right)\leq0
\qquad\text{in }\Omega_{R_k},
\end{equation*}
where $\overline u^{R_k}_{j,R_k}(x):=
\sup_{B_{R_k}(x)}u^{R_k}_j$. 
Since $u_j^{R_k}\to u_j$ locally uniformly in $\Omega$ and $R_k\to0^+$, we have
\[
\overline u^{R_k}_{j,R_k}\to u_j
\qquad\text{locally uniformly in }\Omega.
\]

Therefore, by the stability of viscosity inequalities, letting $R_k\to0^+$ yields
\[
\mathcal M^-\left(u_i-\sum_{j\ne i}u_j\right)\leq0
\qquad\text{in }\Omega.
\]
It remains to prove that each $u_i$ is continuous on $\overline{\Omega}$ with boundary value $f_i$. Fix $i\in\{1,\ldots,K\}$ and $x_0\in\partial\Omega$, and let $\{x_n\}\subset\Omega$ be such that $x_n\to x_0$.
By Proposition~\ref{continuityuptotheboundary:prop},
$u_i^{R_k}\in C(\overline\Omega)$ and
$u_i^{R_k}=f_i^{R_k}$ on $\partial\Omega$.
For each $k$, let $\Phi_i^{R_k}\in C^2(\Omega)\cap C(\overline\Omega)$ solve
\[
\begin{cases}
\mathcal M^-(\Phi_i^{R_k})=0&\text{in }\Omega\\
\Phi_i^{R_k}=f_i^{R_k}&\text{on }\partial\Omega.
\end{cases}
\]
Since $\mathcal M^-(u_i^{R_k})\geq0$  in $\Omega$, the comparison principle yields
$u_i^{R_k}\leq\Phi_i^{R_k}$ in $\Omega$.
Let $\Phi_i\in C^2(\Omega)\cap C(\overline\Omega)$ solve
\[
\begin{cases}
\mathcal M^-(\Phi_i)=0&\text{in }\Omega\\
\Phi_i=f_i&\text{on }\partial\Omega.
\end{cases}
\]
Since $f_i^{R_k}\to f_i$ uniformly on $\partial\Omega$, the comparison principle gives
\[
\|\Phi_i^{R_k}-\Phi_i\|_{L^\infty(\Omega)}
\leq
\|f_i^{R_k}-f_i\|_{L^\infty(\partial\Omega)}
\to0.
\]
Passing to the limit as $k\to\infty$, we obtain
\[
0\leq u_i\leq\Phi_i
\qquad\text{in }\Omega.
\]
Hence
\[
0\leq\limsup_{n\to\infty}u_i(x_n)
\leq
\lim_{n\to\infty}\Phi_i(x_n)
=
f_i(x_0).
\]
Therefore, if $f_i(x_0)=0$, then
\[
\lim_{n\to\infty}u_i(x_n)=0=f_i(x_0).
\]
Assume now that $f_i(x_0)>0$, and set
$\tau:=f_i(x_0)/2$.
Since $f_i^{R_k}\to f_i$ uniformly on $\partial\Omega$,
there exist $\rho_0>0$ and $k_0$ such that
\[
f_i^{R_k}\geq\tau
\qquad\text{on }\partial\Omega\cap B_{\rho_0}(x_0),
\qquad k\geq k_0.
\]
By the separation assumption
\eqref{f_i-f_j_disjointsupport}, there exists
$\eta_\tau>0$, independent of $k$, such that
\[
d(x_0,\operatorname{supp}f_j^{R_k})
\ge R_k+\eta_\tau,
\qquad j\neq i,\quad k\ge k_0.
\]
Shrinking $\rho_0$ if necessary, we may assume that
\[
d(x,\operatorname{supp}f_j^{R_k})
>R_k+\frac{\eta_\tau}{2}
\]
for every $x\in B_{\rho_0}(x_0)$, $j\neq i$, and
$k\ge k_0$.

Moreover, by the separation property of the supports,
\[
\overline u^{R_k}_{j,R_k}=0
\qquad\text{on }\partial\Omega\cap B_{\rho_0}(x_0),
\qquad j\ne i,\quad k\ge k_0.
\]
Set $D:=\Omega\cap B_{\rho_0}(x_0)$.
Arguing as in the proof of
Proposition~\ref{continuityuptotheboundary:prop}, we obtain
\[
\mathcal M^-\left(
u_i^{R_k}-\sum_{j\ne i}\overline u^{R_k}_{j,R_k}
\right)\leq0
\qquad\text{in }D,\quad k\ge k_0.
\]
Let $v\in C(\overline D)$ solve
\[
\begin{cases}
\mathcal M^-(v)=0&\text{in }D\\
v=g&\text{on }\partial D,
\end{cases}
\]
where $g\in C(\partial D)$ is chosen so that, for a fixed $\delta>0$, 
\[
g\leq f_i-\delta
\quad\text{on }\partial\Omega\cap B_{\rho_0}(x_0),
\qquad
g=f_i-\delta
\quad\text{on }\partial\Omega\cap B_{\rho_0/2}(x_0),
\]
and 
$$g\leq
-\sum_{j\neq i}\sup_{k\in\mathbb N}\sup_{(\partial\Omega)_{\leq R_k}}f_j^{R_k}
\qquad\text{on }\Omega\cap\partial B_{\rho_0}(x_0).$$
Since $f_i^{R_k}\to f_i$ uniformly on $\partial\Omega$, for all sufficiently large $k$,
\[
u^{R_k}_i-\sum_{j\neq i}\overline u^{R_k}_{j,R_k}
=f_i^{R_k}
\geq f_i-\delta\geq g
\qquad\text{on }\partial\Omega\cap B_{\rho_0}(x_0).
\]

On the other hand, since
$0\leq \overline u^{R_k}_{j,R_k}\leq \sup_{(\partial\Omega)_{\leq R_k}}f^{R_k}_j$ in $\Omega$, we have on $\Omega\cap\partial B_{\rho_0}(x_0)$
\[
u^{R_k}_i-\sum_{j\neq i}\overline u^{R_k}_{j,R_k}
\geq
-\sum_{j\neq i}\sup_{(\partial\Omega)_{\leq R_k}}f_j^{R_k}
\geq g.
\]
Therefore,
\[
u_i^{R_k}-\sum_{j\neq i}\overline u^{R_k}_{j,R_k}\ge v
\qquad\text{on }\partial D.
\]
By the comparison principle,
\[
u^{R_k}_i\geq u^{R_k}_i-\sum_{j\neq i}\overline u^{R_k}_{j,R_k}\ge v
\qquad\text{in }D.
\]
Passing to the limit as $k\to\infty$, we obtain
\[
u_i\geq v
\qquad\text{in }D.
\]
Hence
\[
\liminf_{n\to\infty}u_i(x_n)
\geq
v(x_0)
=
f_i(x_0)-\delta.
\]
Sending $\delta\to0^+$ yields
\[
\liminf_{n\to\infty}u_i(x_n)\geq f_i(x_0).
\]
Together with the previous upper  bound, this proves
\[
\lim_{n\to\infty}u_i(x_n)= f_i(x_0).
\]
Hence $u_i\in C(\overline{\Omega})$ and $u_i=f_i$ on $\partial\Omega$.
\end{proof}

\appendix
\section{Some properties of Pucci operators}\label{appendix:pucci}

In this section, we recall some basic properties of the Pucci operators that are used throughout the paper.

Let $0<\lambda\leq\Lambda$ be fixed constants. For any $n\times n$ real symmetric matrix $M$, the Pucci extremal operators are defined by
\[
\M^-(M)
:=
\inf\left\{
\operatorname{tr}(AM):
A=A^t,\ \lambda I_n\leq A\leq\Lambda I_n
\right\},
\]
and
\[
\M^+(M)
:=
\sup\left\{
\operatorname{tr}(AM):
A=A^t,\ \lambda I_n\leq A\leq\Lambda I_n
\right\},
\]
where $I_n$ denotes the $n\times n$ identity matrix.

Equivalently, if $e_i=e_i(M)$, $1\leq i\leq n$, are the eigenvalues of $M$, then
\[
\M^-(M)
=
\lambda\sum_{e_i>0}e_i
+
\Lambda\sum_{e_i<0}e_i,
\]
and
\[
\M^+(M)
=
\Lambda\sum_{e_i>0}e_i
+
\lambda\sum_{e_i<0}e_i.
\]

For a function $u\in C^2$, with a slight abuse of notation, we write
\[
\M^\pm(u):=\M^\pm(D^2u).
\]
The operators $\M^-$ and $\M^+$ are fully nonlinear and uniformly elliptic. For a comprehensive discussion of the general theory of fully nonlinear uniformly elliptic equations, we refer the reader to \cite{CL1}. We recall the following basic properties.

\begin{lemma}\label{basic_properties_Pucci}
Let $0<\lambda\leq\Lambda$. For any $n\times n$ real symmetric matrices $M$ and $N$, the following properties hold:
\begin{enumerate}
    \item $\M^-(M)=-\M^+(-M)$.
    \item $\M^{\pm}(tM)=t\M^{\pm}(M)$ for every $t\geq0$.
    \item\label{3prop}
    $\M^-(M)\leq\lambda\operatorname{tr}M$ and
    $\M^+(M)\geq\lambda\operatorname{tr}M$.
    \item\label{4prop}
    $ 
    \M^-(M)+\M^-(N)
    \leq
    \M^-(M+N)
    \leq
    \M^-(M)+\M^+(N).
    $ 
    \item
    $ 
    \M^+(M)+\M^-(N)
    \leq
    \M^+(M+N)
    \leq
    \M^+(M)+\M^+(N).
    $ 
\end{enumerate}
\end{lemma}

Property~\ref{3prop} of Lemma~\ref{basic_properties_Pucci} implies that, for every $C^2$ function $u$,
\[
\M^-(u)\leq\lambda\Delta u.
\]
In particular, if $u$ satisfies
$ 
\M^-(u)\geq0$ 
 in $\Omega
$ 
in the viscosity sense, then
$ 
\Delta u\geq0$ in $ \Omega$  
in the viscosity sense.
Moreover, by property~\ref{4prop}, if $u,v\in C^2(\Omega)$ satisfy
\[
\M^-(u)\geq0,
\qquad
\M^-(v)\geq0
\qquad\text{in }\Omega,
\]
then
\[
\M^-(u+v)\geq0
\qquad\text{in }\Omega.
\]
The same conclusion holds for viscosity subsolutions; see \cite[Theorem~5.8]{CL1}.
These facts are used in the proofs of Theorem~\ref{sharpinterface:thm} and Lemma~\ref{Uniform_Lipschitz_lemma}.

 For the definition of a viscosity solution, we refer the reader to \cite{CL1,IL}.

\begin{theorem}[Harnack inequality]\label{Harnackthm}
\cite[Theorem~4.3]{CL1}
Let $u\in C(B_1(0))$ be nonne\-ga\-tive in $B_1(0)$ and satisfy, in the viscosity sense,
\[
\M^+u\geq0,
\qquad
\M^-u\leq0
\qquad\text{in }B_1(0).
\]
Then there exists a constant $C>0$, depending only on $n$, $\lambda$, and $\Lambda$, such that
\[
\sup_{B_{\frac12}(0)}u
\leq
C\inf_{B_{\frac12}(0)}u.
\]
\end{theorem}

\begin{theorem}[Interior $C^{2,\alpha}$ regularity]\label{C2alphaRegularity}
\cite[Theorem~8.1]{CL1}
Let $u\in C(\overline{B_1(0)})$ be a viscosity solution of
\[
\M^-(D^2u)=0
\qquad\text{in }B_1(0).
\]
Then there exist constants $C>0$ and $\alpha\in(0,1)$, depending only on $n$, $\lambda$, and $\Lambda$, such that $u\in C^{2,\alpha}(B_{\frac12}(0))$
and
\[
\norm{u}_{C^{2,\alpha}(B_{\frac12}(0))}
\leq
C\norm{u}_{L^\infty(B_1(0))}.
\]
\end{theorem}

\begin{theorem}[Comparison Principle]
Let $\Omega$ be a bounded domain of $\R^n$. Assume that $u,v\in C(\overline\Omega)$ satisfy, in the viscosity sense,
\[
\M^-u\geq0,
\qquad
\M^-v\leq0
\qquad\text{in }\Omega.
\]
If $u\leq v$ on $\partial\Omega$, then
$ 
u\leq v $ in $\Omega.$ 
\end{theorem}

For a proof of the comparison principle, we refer the reader to \cite[Theorem~3.6]{CL1}. When $u=0$, we refer to this result as the minimum principle, whereas when $v=0$, we refer to it as the maximum principle.

We conclude this section by recalling the strong comparison principle; see \cite[Proposition~4.9]{CL1}.

\begin{theorem}[Strong Comparison Principle]\label{strong_maximum_principle}
Let $\Omega$ be a domain of $\R^n$. Let $u,v\in C(\Omega)$ satisfy, in the viscosity sense,
\[
\M^-u\geq0,
\qquad
\M^-v\leq0
\qquad\text{in }\Omega.
\]
Assume that $u\leq v$ in $\Omega$. Then either
$ 
u<v $ in $ \Omega,$ 
or
$ 
u\equiv v$
in $\Omega.$ 
\end{theorem}
When $u=0$, we refer to this result as the
strong minimum principle, whereas when $v=0$,
we refer to it as the strong maximum principle.
\section{Barriers}\label{appendix:barriers}

This section is devoted to the construction of barrier functions for the negative Pucci operator.

\begin{lemma}
[Barriers]
\label{fondamentalsollem}
Assume $r,\gamma,c>0$,  and let $$\psi(x)=c\left(\frac{r^\gamma}{|x|^\gamma}-1\right),\qquad x\neq 0.$$
Then the following properties hold.

\begin{itemize}

\item[i)] For all  $x\neq 0$, 
$$\psi(x)\geq \frac{c\gamma}{r}(r-|x|).$$
\item[ii)] If $\gamma\geq \frac{\Lambda(n-1)-\lambda}{\lambda}$, then $\sM^-(\psi)(x)\ge 0$ for all $x\neq 0$.
\item[iii)] If $\gamma\geq \frac{\lambda(n-1)-\Lambda}{\Lambda}$, then 
$\sM^-(-\psi)(x)\leq 0$  for all $x\neq 0$.
\end{itemize}
\end{lemma}
\begin{proof}
Denote $\rho=|x|$ and let $\psi(\rho)=c\left(\frac{r^\gamma}{\rho^\gamma}-1\right)$. Then using that $\psi(r)=0$, $\psi'(r)=-\frac{c\gamma}{r}$ and  $\psi''(\rho)\ge 0$,
we get
$$\psi(\rho)\ge \frac{c\gamma}{r}(r-\rho),$$ which gives (i). 

Next, the Hessian matrix of $\psi$ is given by 
$$D^2\psi(x)=\frac{c\gamma r^\gamma}{|x|^{\gamma+2}}\left((\gamma+2)\frac{x\otimes x}{|x|^2}-I_n\right),$$
where $I_n$ is the $n\times n$ identity matrix. 

The matrix
$(\gamma+2)\frac{x\otimes x}{|x|^2}-I_n$
has eigenvalues $-1$, with multiplicity $n-1$,
and $\gamma+1$, with multiplicity one.
Consequently,
$$\sM^-(\psi)=\frac{c\gamma r^\gamma}{|x|^{\gamma+2}}\left[\lambda (\gamma+1)-\Lambda(n-1)\right].$$ 
Property  (ii) follows.

Similarly, (iii) follows from 
$$\sM^-(-\psi)=-\sM^+(\psi)=-\frac{c\gamma r^\gamma}{|x|^{\gamma+2}}\left[\Lambda (\gamma+1)-\lambda(n-1)\right].$$

\end{proof}
\begin{lemma}\label{susolution-tangentballlem} Assume that $u\in C(\overline{B_r(x_0)})$ satisfies in the viscosity sense
\[
\begin{cases}
\sM^-u\le 0&\text{in }\left\{\frac{r}{2}<|x-x_0|<r\right\}\\
u\geq 0&\text{on }\partial B_r(x_0)\\
u\geq m> 0&\text{on }\partial B_{\frac{r}{2}}(x_0).
\end{cases}
\]
Then, there exists $C>0$ depending on $n,\,\lambda,\,\Lambda$ such that, for $\frac{r}{2}\le|x-x_0|\le r$, 
$$u(x)\geq\frac{C m}{r}d(x,\partial B_r(x_0)).$$
\end{lemma}
\begin{proof}
Let $\psi$ be defined by 
$$\psi(x)=c\left(\frac{r^\gamma}{|x-x_0|^\gamma}-1\right),\quad x\neq x_0,$$
with 
$$c=\frac{m}{2^\gamma-1}\quad\text{and }\quad  \gamma\geq \max\left\{1,\frac{\Lambda(n-1)-\lambda}{\lambda}\right\}.$$ Then, by Lemma~\ref{fondamentalsollem}, $\psi$ satisfies
\[
\begin{cases}
\sM^-\psi\ge 0&\text{in }\left\{\frac{r}{2}<|x-x_0|<r\right\}\\
\psi= 0&\text{on }\partial B_r(x_0)\\
\psi= m&\text{on }\partial B_{\frac{r}{2}}(x_0).
\end{cases}
\]
The lemma follows from the comparison principle together with property  (i) of Lemma~\ref{fondamentalsollem}. 
\end{proof}
By an analogous barrier argument, we obtain the following upper estimate.
\begin{lemma}\label{subsolution-tangentballlem} Assume that  $u\in C(\overline{B_r(x_0)})$ satisfies in the viscosity sense
\[
\begin{cases}
\sM^-u\ge 0&\text{in }\left\{\frac{r}{2}<|x-x_0|<r\right\}\\
 u\leq M,\, M>0&\text{on }\partial B_r(x_0)\\
u\leq 0&\text{on }\partial B_{\frac{r}{2}}(x_0).
\end{cases}
\]
Then, there exists $C>0$ depending on $n,\,\lambda,\,\Lambda$ such that, for $\frac{r}{2}\le |x-x_0|\le r$, 
$$u(x)\leq\frac{C M}{r}d(x,\partial B_\frac{r}{2}(x_0)).$$
\end{lemma}
We conclude the section with a proposition that is used in the proof of Lemma~\ref{Uniform_Lipschitz_lemma}.
\begin{proposition}\label{wallbarriersprop}
Let $x_0\in\partial B_h(0)$ and let $0<r\leq h$. Assume that
$u\in C(\overline{B_r(x_0)})$ satisfies, in the viscosity sense,
\[
\begin{cases}
\sM^-u\ge 0&\text{in }B_r(x_0)\setminus \overline{B_h(0)}\\
u= 0&\text{on }\partial B_h(0)\cap B_r(x_0) \\
0\leq u\leq M&\text{on } B_r(x_0)\setminus  B_h(0).
\end{cases}
\]
Then, there exists $C>0$ depending on $n,\,\lambda,\,\Lambda$ such that,  
$$u(x)\leq\frac{C M}{r}d(x,\partial B_h(0)),$$
for all $x\in B_\frac{r}{2}(x_0)\setminus B_h(0)$ such that $d(x,\partial B_h(0))<r/8$.
\end{proposition}
    \begin{proof}
Let
$x\in B_\frac{r}{2}(x_0)\setminus B_h(0),$ with 
$d(x,\partial B_h(0))<\frac r8,$
and let $x'\in\partial B_h(0)$ be the point realizing the distance from
$x$ to $\partial B_h(0)$. Then
$$
|x'-x_0|
\le |x-x_0|+|x-x'|
<\frac r2+\frac r8
=\frac{5r}{8}.
$$

Since $r\le h$, there exists a ball $B_\frac{r}{8}(y)\subset B_h(0)$ tangent to
$\partial B_h(0)$ at $x'$. Moreover,
$
B_\frac{r}{4}(y)\subset B_r(x_0).
$
Indeed,
$$
|y-x_0|
\le |y-x'|+|x'-x_0|
<\frac r8+\frac{5r}{8}
=\frac{3r}{4}.
$$ 
Extending $u$ by zero in $B_h(0)$, we still have
$
\M^-u\geq0
$
in the viscosity sense in $B_r(x_0)$. Hence Lemma~\ref{subsolution-tangentballlem} applies in $B_\frac{r}{4}(y)\setminus B_\frac{r}{8}(y) $. Since 
$ d(x,\partial B_h(0))=d(x,\partial B_\frac{r}{8}(y))$,  it follows that 
$$
u(x)
\le
\frac{CM}{r}
d(x,\partial B_h(0)),
$$
which proves the result.
\end{proof}

\section{A property of subharmonic functions}\label{appendix:subharmonic}
We recall a well-known decay estimate for nonnegative subharmonic functions whose positivity set has small measure. We include the proof for completeness.
\begin{lemma}\label{Linfinitydecayharmonic}
Let $u$ be a  nonnegative subharmonic function in $B_1(0)$. Assume that $\sup_{B_1(0)}u\leq 1$ and that there exists $\delta\in(0,1)$ such that 
$$\frac{|\{u>0\}\cap B_1(0)|}{|B_1(0)|}\le \delta.$$
Then, for every $r\in \left(0,1\right)$, we have 
$$\sup_{B_r(0)}u\leq \delta (1-r)^{-n}.$$
\end{lemma}
\begin{proof}
Fix  $r\in \left(0,1\right)$ and let $x\in B_r(0)$. Then $B_{1-r}(x)\subset B_1(0)$. By the mean value inequality and the fact that $0\le u\le1$, 
 we have
\begin{align*}u(x)&\leq \frac{1}{|B_{1-r}(x)|}\int_{B_{1-r}(x)}u(y)\,dy\leq  \frac{1}{|B_{1-r}(x)|}\int_{B_{1}(0)}u(y)\,dy\\&\leq \frac{|\{u>0\}\cap B_1(0)|}{|B_{1-r}(x)|}\leq \delta (1-r)^{-n}.
\end{align*}
\end{proof}

\section{The monotonicity formula}\label{appendix:monotonicity}
We recall the Alt--Caffarelli--Friedman monotonicity formula for two nonnegative subharmonic functions with disjoint positivity sets;  see \cite{Geometric_Free_Boundary} for a proof.
\begin{theorem}[Monotonicity formula]\label{mootonicitythm}
Let $u,v\in C(B_1(0))$ be nonnegative subharmonic functions in $B_1(0)$. Assume $uv=0$ in $B_1(0)$ and   $u(0)=v(0)=0$.  Let 
$$J_r(u,v)=\frac{1}{r^4}\int_{B_r(0)} \frac{\vert  \nabla u \vert^{2}}{\vert x\vert^{n-2}}\, dx \int_{B_r(0)} \frac{\vert  \nabla v \vert^{2}}{\vert x \vert^{n-2}} \, dx,\qquad 0<r<1.$$
Then $J_r(u,v)$ is finite and nondecreasing in $r$. 
Moreover, $$J_r(u,v)\leq C(n)\|u\|^2_{L^2(B_1)}\|v\|^2_{L^2(B_1)},\qquad 0<r\le\frac12.$$
\end{theorem}
\section{A geometric criterion for $C^{1,1}$ regularity}
\label{appendix:C11regularity}

We provide a geometric sufficient condition for the
$C^{1,1}$ regularity of corresponding free boundary
branches, as required in Theorem~\ref{equalanglethm}.

\begin{lemma}\label{largerballlemma}
Let $n\ge 2$, and let $S_i,S_j\subset\mathbb R^n$
be open sets satisfying
$d(S_i,S_j)\ge R.$ Let $\Gamma_i\subset\partial S_i$ and
$\Gamma_j\subset\partial S_j$ be corresponding
regular $C^1$ hypersurface portions, with
distance-$R$ correspondence
\[
y=T(x)=x+R\nu_i(x),
\]
where $\nu_i(x)$ is the exterior unit normal
to $S_i$ at $x$ and
$\nu_j(y)=-\nu_i(x)$. Assume that there exists $\delta>0$ such that,
for every corresponding pair $(x,y)$, the balls
\[
B_{R+\delta}\bigl(x+(R+\delta)\nu_i(x)\bigr)
\quad\text{and}\quad
B_{R+\delta}\bigl(y+(R+\delta)\nu_j(y)\bigr)
\]
are exterior tangent balls to $S_i$ and $S_j$,
respectively. Then the distance-$R$ correspondence is
bi-Lipschitz. More precisely,
\[
\frac{\delta}{R+\delta}|x-x'|
\le |T(x)-T(x')|
\le \frac{R+\delta}{\delta}|x-x'|.
\]
Consequently, the unit normals to both
hypersurface portions are Lipschitz continuous,
and hence both portions are uniformly of class
$C^{1,1}$.
\end{lemma}
\begin{proof}
Set $\rho=R+\delta$ and consider two corresponding
pairs $(x,y)$ and $(x',y')$. Set
\[
    e:=\frac{y-x}{R},
    \qquad
    e':=\frac{y'-x'}{R},
    \qquad h:=x'-x,\qquad k:=y'-y.
    \]
Then
\begin{equation}\label{largerball:relation}
    k=h+R(e'-e).
\end{equation}

By the exterior-ball condition on $S_j$, we have
\[
    B_\rho(y-\rho e)\cap S_j=\emptyset,
    \qquad
    B_\rho(y'-\rho e')\cap S_j=\emptyset.
\]
Since $y,y'\in\partial S_j$, it follows that
\[
    |k+\rho e|^2\ge\rho^2,
    \qquad
    |k-\rho e'|^2\ge\rho^2.
\]
Expanding these inequalities gives
\[
    k\cdot e\ge-\frac{|k|^2}{2\rho},
    \qquad
    k\cdot e'\le\frac{|k|^2}{2\rho}.
\]
Consequently,
\[
    k\cdot(e'-e)\le\frac{|k|^2}{\rho}.
\]
Using \eqref{largerball:relation}, we obtain
\[
    \frac{|k|^2-k\cdot h}{R}
    \le\frac{|k|^2}{\rho},
\]
and therefore
\[
    \left(1-\frac R\rho\right)|k|^2
    \le k\cdot h
    \le |k||h|.
\]
Since $\rho>R$, this yields
\begin{equation}\label{largerball:lip1}
    |y-y'|\le\frac{\rho}{\rho-R}|x-x'|.
\end{equation}

Interchanging the roles of $S_i$ and $S_j$
and using the exterior tangent balls on $S_i$,
the same argument gives
\begin{equation}\label{largerball:lip2}
    |x-x'|\le\frac{\rho}{\rho-R}|y-y'|.
\end{equation}

Moreover, by \eqref{largerball:relation}
and \eqref{largerball:lip1},
\[
\begin{aligned}
|e'-e|
&=\frac{|k-h|}{R}\le\frac{|k|+|h|}{R}\le
\frac{2\rho-R}{R(\rho-R)}|h|.
\end{aligned}
\]
Thus
\[
    |\nu_i(x')-\nu_i(x)|
    \le
    \frac{R+2\delta}{R\delta}|x'-x|.
\]
Using \eqref{largerball:lip2}, we obtain the
analogous estimate for the exterior unit normal
$\nu_j(y)=-e$ along $\Gamma_j$.
 Consequently, both hypersurface portions are
uniformly of class $C^{1,1}$.
\end{proof}

\end{document}